\documentclass{article}
\usepackage{graphicx} 
\usepackage{float} 
\usepackage[margin=1in]{geometry}
\usepackage{amsmath, amssymb, amsfonts, amsthm}
\usepackage{booktabs}
\usepackage{array}
\usepackage{longtable}
\usepackage{hyperref}
\usepackage{authblk}

\usepackage{ulem}
\usepackage{amsmath,amsfonts,bm}

\def\eqref#1{equation~\ref{#1}}

\def\1{\bm{1}}

\def\ru{{\textnormal{u}}}

\def\rw{{\textnormal{w}}}

\def\rvu{{\mathbf{i}}}

\def\rvu{{\mathbf{u}}}

\def\rvw{{\mathbf{w}}}

\def\rvx{{\mathbf{x}}}
\def\rvy{{\mathbf{y}}}

\def\vzero{{\bm{0}}}

\def\vphi{\bm\phi}
\def\vpsi{\bm\psi}
\def\va{{\bm{a}}}
\def\vb{{\bm{b}}}
\def\vc{{\bm{c}}}

\def\vf{{\bm{f}}}
\def\vg{{\bm{g}}}

\def\vp{{\bm{p}}}

\def\vr{{\bm{r}}}

\def\vv{{\bm{v}}}
\def\vw{{\bm{w}}}
\def\vx{{\bm{x}}}

\def\mA{{\bm{A}}}
\def\mB{{\bm{B}}}

\def\mD{{\bm{D}}}

\def\mG{{\bm{G}}}

\def\mI{{\bm{I}}}

\def\mQ{{\bm{Q}}}

\def\mS{{\bm{S}}}

\def\mV{{\bm{V}}}

\def\mPhi{{\bm{\Phi}}}

\def\mSigma{{\bm{\Sigma}}}
\def\mPsi{\bm\Psi}
\def\mXi{\bm\Xi}
\DeclareMathAlphabet{\mathsfit}{\encodingdefault}{\sfdefault}{m}{sl}
\SetMathAlphabet{\mathsfit}{bold}{\encodingdefault}{\sfdefault}{bx}{n}

\def\gH{{\mathcal{H}}}

\newcommand{\E}{\mathbb{E}}

\newcommand{\R}{\mathbb{R}}

\newcommand{\Var}{\mathrm{Var}}

\newcommand{\Cov}{\mathrm{Cov}}

\DeclareMathOperator*{\argmin}{arg\,min}

\usepackage[usenames,dvipsnames]{color}

\DeclareMathOperator{\dif}{d \!}
\def\dt{\dif t}
\def\dx{\dif x}
\def\ds{\dif s}

\def\xdom{\mathcal{D}}
\DeclareMathOperator{\spn}{span}
\newcommand{\inp}[1]{\langle #1 \rangle}
\newcommand{\norm}[1]{|| #1 ||}
\newcommand{\abs}[1]{| #1 |}
\newcommand{\loss}{\mathcal{L}}
\newtheorem{lemma}{Lemma}
\newtheorem{remark}{Remark}
\newtheorem{theorem}[lemma]{Theorem}
\newtheorem{proposition}[lemma]{Proposition}
\newtheorem{corollary}[lemma]{Corollary}
\newtheorem{assumption}[lemma]{Assumption}
\providecommand{\vbias}{\boldsymbol{\beta}}
\providecommand{\mFeat}{\mXi}

\title{Identification of Diffusion and Reaction Functions from Stochastic Diffusion-Reaction PDEs}
\author[2]{Ziheng Guo}
\author[1]{Igor Cialenco}
\author[2]{Ming Zhong}
\affil[1]{School of Computing, Illinois Institute of Technology, Chicago, IL}
\affil[2]{Department of Mathematics, University of Houston, Houston, TX}
\date{December 8, 2026}
\makeatletter
\renewcommand{\eqref}[1]{\textup{\tagform@{\ref*{#1}}}}
\makeatother
\begin{document}
\maketitle
\begin{abstract}
We study the identification of a spatially varying diffusion coefficient $\theta(x)$ and a nonlinear reaction function $f(u)$ in a one-dimensional stochastic reaction-diffusion equation driven by additive space-time white noise, from continuous-time observations of finitely many spectral modes of a single solution path. We close the projected system on the observed modes and represent $\theta$ and $f$ in finite-dimensional hypothesis spaces. Girsanov's theorem yields a negative log-likelihood for the closed system that is quadratic in the unknown coefficients. We use it as a negative log-quasi-likelihood for the observed modes. Joint estimation reduces to a single linear system whose invertibility is characterized by a feature-rank condition. We propose a joint estimator of $\theta$ and $f$, and a sequential estimator that first estimates $\theta$ with the reaction omitted and then learns $f$ with the learned $\hat\theta$. We show that the estimation error nevertheless decomposes exactly into a closure bias, which enters only through its projection onto the features, and a martingale term whose quadratic variation is the information matrix. This yields consistency and asymptotic normality under explicit conditions on the information and the projected closure residual. In simulations of the stochastic Allen--Cahn equation, the variability of the diffusion estimator decreases as more modes are observed, both with and without a reaction term. The variability of the reaction estimator decreases as the observation horizon grows.
\end{abstract}
\section{Introduction}\label{sec:introduction}
Stochastic partial differential equations (SPDEs) provide a natural framework for spatially extended systems whose evolution is shaped by both deterministic mechanisms and persistent random forcing. They arise whenever diffusion, transport, or reaction acts across space while unresolved scales, environmental variability, or microscopic fluctuations remain dynamically relevant; see, for example, \cite{LototskyRozobsky2017Book, LiuRockner2015, RozovskyLototsky2018}. In many applications the form of the equation is only partially known, and physical considerations may identify the relevant differential operators, but spatially varying coefficients and nonlinear terms must still be inferred from data. Recovering such functional parameters is an inverse problem for an infinite-dimensional stochastic system, and it is considerably more delicate than its deterministic or finite-dimensional counterparts.

In this work, we study this problem for a class of stochastic diffusion--reaction equations with additive noise of the form
\begin{equation}\label{eq:intro-spde}
\dif\ru(t,x) = \bigl[\theta(x)\Delta\ru(t,x) + f(\ru(t,x))\bigr]\,\dt + \sigma\,\dif\rw(t,x), \qquad (t,x) \in[0,T]\times\xdom,
\end{equation}
on $\xdom=(0,2\pi)$ with homogeneous Dirichlet boundary conditions. Here $\theta$ is an unknown, spatially varying diffusion coefficient, $f$ is an unknown and typically nonlinear reaction function, $\sigma>0$ is the noise intensity, and $\rw$ is a cylindrical Wiener process on $L^2(\xdom)$, so that $\dif\rw$ represents space--time white noise. Following the spectral approach to statistical inference for SPDEs \cite{HuebnerRozovskii1995, IC2018}, we assume that the data consist of the first $N$ \emph{modes} of one solution path, that is, the Galerkin or Fourier coefficients
\[
\ru_k(t)=\inp{\ru(t,\cdot),h_k}, \qquad k=1,\ldots,N,
\]
are observed continuously on $[0,T]$. Our objective is to recover $\theta$ and $f$ simultaneously from these finitely many modes.

Several features make this problem challenging. First, multiplication by a nonconstant $\theta$ does not commute with the spectral projection, so the diffusion operator couples the observed modes and, unlike in the constant-coefficient case, the projected equation is not diagonal. Second, a nonlinear reaction maps resolved modes into unresolved ones. Consequently, the first $N$ modes of the solution do not form a closed $N$-dimensional system, even when they are observed without measurement error, and the likelihood derived from the closed system serves as a quasi-likelihood. Third, $\theta$ and $f$ both contribute to the drift and may partially explain the same observed motion. Their joint recovery therefore requires an identifiability condition on the observed modes, rather than merely linear independence of the scalar basis functions used to represent $\theta$ and $f$. Finally, the two unknowns are informed by the data in very different ways. The diffusion term multiplies the highest-order derivative and, as in the constant-coefficient case \cite{HuebnerRozovskii1995, IC2018}, becomes increasingly identifiable as more modes are observed over a fixed time interval. The reaction term is of lower order and, much like the drift of a finite-dimensional stochastic differential equation (SDE), can in general only be identified consistently as the observation horizon grows, unless additional structure such as small diffusivity is exploited \cite{PasemannStannat2020, HildebrandtTrabs2023, GaudlitzReiss2023}.

We build on the noise-informed, trajectory-based likelihood framework for stochastic dynamics developed in \cite{guo2024learning, guo2026learning, guo2025learning}. We approximate the dynamics of the observed modes by the Galerkin system closed on those modes, and represent $\theta$ and $f$ in finite-dimensional hypothesis spaces, for instance spanned by B-splines. Since the projected noise is a finite-dimensional Brownian motion with constant covariance, Girsanov's theorem yields an explicit likelihood for the closed system. We use this likelihood as a quasi-likelihood for the observed modes. The projected drift is linear in the unknown coefficient vectors, so the negative log-likelihood is a quadratic function of the diffusion and reaction coefficients. Its minimizer solves a single linear system, and its Hessian has a block structure that exposes both the information about each unknown and the interaction between the two families of features. This structure suggests two estimation strategies: a \emph{joint} estimator that minimizes the full loss, and a \emph{sequential} estimator that first estimates $\theta$ with the reaction omitted and then estimates $f$ with $\theta$ fixed at its estimate. The latter is motivated by the known robustness of diffusivity estimators to unknown or misspecified lower-order terms \cite{IC2018, PasemannStannat2020, ACP2023}.

Because the closed Galerkin system is only an approximation, the observed modes have a different drift from the closed model, and the asymptotic theory of spectral maximum likelihood estimators, developed mainly for diagonalizable equations whose projected systems are closed \cite{HuebnerRozovskii1995, IC2018}, does not apply directly. Our analysis starts instead from an exact identity: the estimation error is the sum of a \emph{closure bias}, through which the unobserved modes enter only via the projection of the closure residual onto the observed features, and a martingale term whose quadratic variation is the Hessian of the loss, that is, the information matrix. Schur complements yield separate error bounds for the two coefficient vectors. We give sufficient information and closure conditions for consistency and asymptotic normality. For a spatially varying $\theta$, control of the projected diffusion closure remains open.

The main contributions of this paper are as follows.
\begin{itemize}
\item We formulate a noise-informed and finite-mode likelihood for the joint nonparametric recovery of a spatially varying diffusion coefficient and a nonlinear reaction function in a stochastic reaction-diffusion equation.
\item We give a transparent identifiability criterion for the joint estimator (Lemma~\ref{lem:joint_identifiability_paper}).
\item We develop and compare joint and sequential estimation strategies, and show that the joint estimator is more accurate when few modes are observed, while the two strategies agree as $N$ grows.
\item We derive an exact representation of the estimation error (Theorem~\ref{thm:error_representation}) and use it to obtain separate bounds for the diffusion and reaction estimators.
\item We investigate empirically how the estimation errors depend on the number of observed modes $N$, the observation horizon $T$, and the number of independent trajectories $M$, and we examine the covariance structure of the diffusion estimator. 
\end{itemize}

The remainder of the paper is organized as follows. Section~\ref{sec:related_methods} reviews related work. Section~\ref{sec:model} introduces the stochastic diffusion--reaction model, its spectral representation, and the Galerkin approximation. Section~\ref{sec:learning} constructs the finite-mode likelihood, derives the joint and sequential estimators, states the identifiability condition, and defines the performance measures. Section~\ref{sec:error_analysis} derives the exact error representation, proves consistency and asymptotic normality under explicit conditions, and identifies what remains open for a spatially varying diffusion. Section~\ref{sec:examples} presents the numerical studies, including the comparison of joint and sequential learning, the recovery of a vanishing reaction term, empirical convergence rates, and the covariance of the diffusion estimator. Section~\ref{sec:conclusion} concludes the paper and discusses directions for future work.
\subsection{Related Methods}\label{sec:related_methods}
Parameter estimation for parabolic SPDEs has developed into a substantial theory over the past three decades; see \cite{IC2018} and \cite[Chapter~6]{LototskyRozobsky2017Book} for overviews. The most studied observation scheme is the spectral approach introduced in \cite{HKR1993, HuebnerRozovskii1995}, in which the first $N$ Fourier modes of the solution are observed continuously in time. Because the laws of the solution corresponding to different diffusivities are mutually singular, the coefficient of the leading-order operator can be estimated consistently on a fixed time interval as $N\to\infty$, and the maximum likelihood estimator is asymptotically normal and efficient. This approach has been extended to non-commuting operators, time-dependent coefficients, and other settings surveyed in \cite{IC2018}, to hypothesis testing \cite{cialenco2014note, CIALENCO2015819}, to Fourier modes sampled discretely in time \cite{CDVK2020}, and recently to anisotropic viscosities in the stochastic primitive equations \cite{cialenco2025estimation}. For observations that are discrete in physical space and time, estimators based on power variations and realized volatilities have been developed \cite{CialencoHuang2020, BibingerTrabs2020, Chong2020}. A further observation scheme, based on local measurements of the solution against spatially localized test functions, was introduced in \cite{AltmeyerReiss2021} and extended to multiple measurements in \cite{ATW2024}.

Nonlinear equations were first treated within the spectral approach for the stochastic Navier--Stokes equations \cite{CialencoGlattHoltz2011}, by splitting the solution into a linear part and a more regular nonlinear part. This idea has since been developed for semilinear stochastic reaction--diffusion equations under spectral \cite{PasemannStannat2020}, local \cite{ACP2023}, and discrete \cite{CKP2023, HildebrandtTrabs2023} observations. A recurring conclusion of these works is that the diffusivity can be estimated consistently even when the nonlinear reaction is unknown or misspecified \cite{PasemannStannat2020, ACP2023}. With few exceptions, however, the diffusivity is a scalar constant. A spatially varying diffusion coefficient was estimated by a sieve-type maximum likelihood method in \cite{AiharaBagchi1989}, with consistency only as $T\to\infty$, and pointwise from local measurements of a linear SPDE in \cite{AltmeyerReiss2021}. Inference on the reaction term itself is more recent. Joint estimation of the diffusivity and finitely many reaction parameters was carried out in \cite{PFABS2021} for activator--inhibitor models of intracellular dynamics. Nonparametric estimators of the reaction function have been obtained by least squares from discrete observations as $T\to\infty$ \cite{HildebrandtTrabs2023}, and on a fixed time horizon by exploiting small diffusivity \cite{GaudlitzReiss2023} or spatial ergodicity \cite{Gaudlitz2026}, including in a Bayesian framework \cite{AltmeyerGaudlitz2025}. In these works on reaction estimation, the diffusivity is either known or a scalar parameter. To the best of our knowledge, the simultaneous nonparametric recovery of a spatially varying diffusion coefficient and a nonlinear reaction function from finitely many spectral modes has not been addressed.

In parallel, equation-based learning has become an active area of scientific machine learning. Prominent examples include sparse regression over libraries of candidate terms, such as the sparse identification of nonlinear dynamics (SINDy) \cite{sindy}, its PDE counterpart \cite{Rudy2017}, and its weak-form variant \cite{weak_sindy}; physics-informed neural networks (PINNs) \cite{pinn2019}; and neural ordinary differential equations \cite{chen2018neural}. Within this family, variational inverse-problem formulations based on trajectory data have been developed to learn interaction laws in high-dimensional systems of interacting agents while avoiding the curse of dimensionality \cite{LZTM2019, ZMM2020, MMQZ2021, FMMZ2022, FM2023}. These methods were originally designed for deterministic dynamics, in which stochastic forcing is commonly treated as observation error or as a residual to be suppressed. Several have since been extended to stochastic settings. Sparse regression has been adapted to SDEs by estimating drift and diffusion from short-time increments \cite{BNC2018, Callaham2021, wanner2024higher}, and to interacting particle systems through their mean-field equations \cite{MessengerBortz2022}. PINNs have been used to solve forward and inverse problems for SPDEs \cite{ZGK2020}, neural ODEs have been generalized to neural SDEs \cite{Li2020SDE} and neural SPDEs \cite{Salvi2022}, and interaction kernels have been learned from stochastic particle systems by maximum likelihood \cite{lu2022}. For SPDEs, \cite{Mathpati2024} combine a Kramers--Moyal expansion with sparse Bayesian regression to select the terms of stochastic Allen--Cahn and Nagumo equations. Most of these approaches either estimate the drift from finite-difference approximations of increments or aim to learn solution operators rather than interpretable coefficient functions. Moreover, to our knowledge, identifiability and convergence with respect to the number of observed spectral modes have not been analyzed for them.

The present work belongs to a line of trajectory-based maximum likelihood estimators for stochastic dynamics that explicitly account for the structure of the noise \cite{guo2024learning, guo2026learning, guo2025learning}. In \cite{guo2026learning}, a Galerkin spectral discretization was used to recast a stochastic diffusion equation as a high-dimensional SDE, from whose observed modes a spatially varying diffusion function was inferred. That work did not include a reaction term, and the dependence of the estimator on the number of observed modes was not studied systematically. Here we add an unknown nonlinear reaction, which destroys the closure of the projected system and introduces a second, competing family of features in the drift. We characterize the resulting joint identifiability, compare joint and sequential estimation, and quantify empirically how the estimation errors depend on $N$, $T$, and $M$.
\section{Model Equation and Theoretical Background}\label{sec:model}
The nonlinear reaction-diffusion PDEs with stochastic additive noise considered here is given as follows
\begin{equation}\label{eq:SPDE_reaction_general_paper}
\dif\ru(t, x) = \big[\theta(x)\Delta\ru(t,x) + f(\ru(t, x))\big]\,\dt + \sigma\,\dif\rw(t, x), \qquad (t, x)\in[0,T]\times\xdom,
\end{equation}
where $\xdom=(0,2\pi)$. We impose homogeneous Dirichlet boundary conditions $\ru(t,0)=\ru(t,2\pi)=0$ and the initial condition $\ru(0,x)=0$. As in the introduction, $\rw$ is a cylindrical Wiener process on $L^2(\xdom)$.
\begin{remark}
Under fairly general assumptions \cite{LiuRockner2015, DaPratoZabczyk2014,Cerrai2001}, equation \eqref{eq:SPDE_reaction_general_paper} has a unique mild solution.  For example, it is enough to assume that $\theta$ is measurable and bounded away from zero, e.g., there exist constants $0< \theta_0 \le \theta_1 < \infty$ such that $\theta_0 \le \theta(x) \le \theta_1$ for all $x \in \xdom$, function $f \in C(\mathbb{R})$, is one sided Lipschitz continuous, and with polynomial growth. Then, \eqref{eq:SPDE_reaction_general_paper} admits a unique mild solution $\ru$ with $\mathbb{P}$-a.s.\ continuous trajectories, $\ru \in C\big([0,T];C_0(\bar{\xdom})\big)$, where $C_0(\bar{\xdom})=\{v\in C(\bar{\xdom}):v(0)=v(2\pi)=0\}$. In particular, these are satisfied  by every polynomial $f$ of odd degree with negative leading coefficient, and include the Allen--Cahn nonlinearity $f(u)=a(u-u^3)$ with $a > 0$.  We further assume that $\theta\in C^2(\bar\xdom)$ for convergence analysis and learning; see Remark~\ref{rem:c2_req} for details.
\end{remark}
In what follows we assume that the spatially varying diffusion function \(\theta\) and the nonlinear reaction function \(f\) are unknown. 
\subsection{Spectral Formulation and Galerkin Approximation}\label{subsec:spectral_galerkin}
We start by introducing the Galerkin approximation of the SPDE \eqref{eq:SPDE_reaction_general_paper}.  We assume that we work in the Hilbert space 
\[
\gH = L^2_0(\xdom) = \{\int_{\xdom} f^2(x) \, dx < \infty \ \big| \ f(x) = 0, \quad \forall x \in \partial\xdom\}.
\]
with the usual inner product $\inp{f, g} = \int_{\xdom} f(x)g(x) \, \dx$, for $f, g \in \gH$.
Let \(\{h_k\}_{k\in\mathbb N}\) be the orthonormal eigenbasis of the Dirichlet Laplacian,
\[
\Delta h_k=-\lambda_k h_k, \quad \text{on \(\mathcal D=(0,2\pi)\)} \quad \text{and} \quad h_k(0) = h_k(2\pi) = 0.
\]
Hence
\begin{equation}
\label{eq:laplacian_eigenpairs_paper}
h_k(x)=\frac{1}{\sqrt{\pi}}\sin\!\left(\frac{kx}{2}\right), \qquad \lambda_k=\frac{k^2}{4}, \qquad k\in\mathbb N.
\end{equation}
To include spatially weighted noise in the estimation formulas, we use the formal expansion
\[
\rw(t,x) = \sum_{k\in\mathbb N}q_k h_k(x)\rw_k(t),
\]
where \(\{\rw_k\}_{k\ge1}\) are independent standard Brownian motions. The space--time white noise model above corresponds to $q_k=1$ for every $k$. More generally, we allow known positive modal amplitudes $q_k$ whenever the solution and mode equations satisfy the assumptions of Section~\ref{sec:error_analysis}. In this case the variance per unit time of the noise in mode $k$ is $\sigma^2 q_k^2$.  For \(N_*\in\mathbb N\), define
\[
\gH_{N_*}=\spn\{h_1,\ldots,h_{N_*}\}, \qquad P^{N_*}: \gH\to \gH_{N_*}.
\]
Then the exact projection becomes
\[
\ru^{N_*}(t, x) = P^{N_*}\ru(t, x) = \sum_{k = 1}^{N_*}u_k(t)h_k(x),
\]
which formally satisfies
\begin{equation}\label{eq:true_projected_SPDE_paper}
\dif\ru^{N_*}(t, x) = P^{N_*}\big[\theta(x)\Delta\ru(t, x)+ f(\ru(t, x))\big]\, \dt + \sigma\dif\rw^{N_*}(t, x), \qquad P^{N_*}\rw(t, x) = \rw^{N_*}(t, x).
\end{equation}
\begin{figure}[t]
    \centering
    \includegraphics[width=0.95\linewidth]{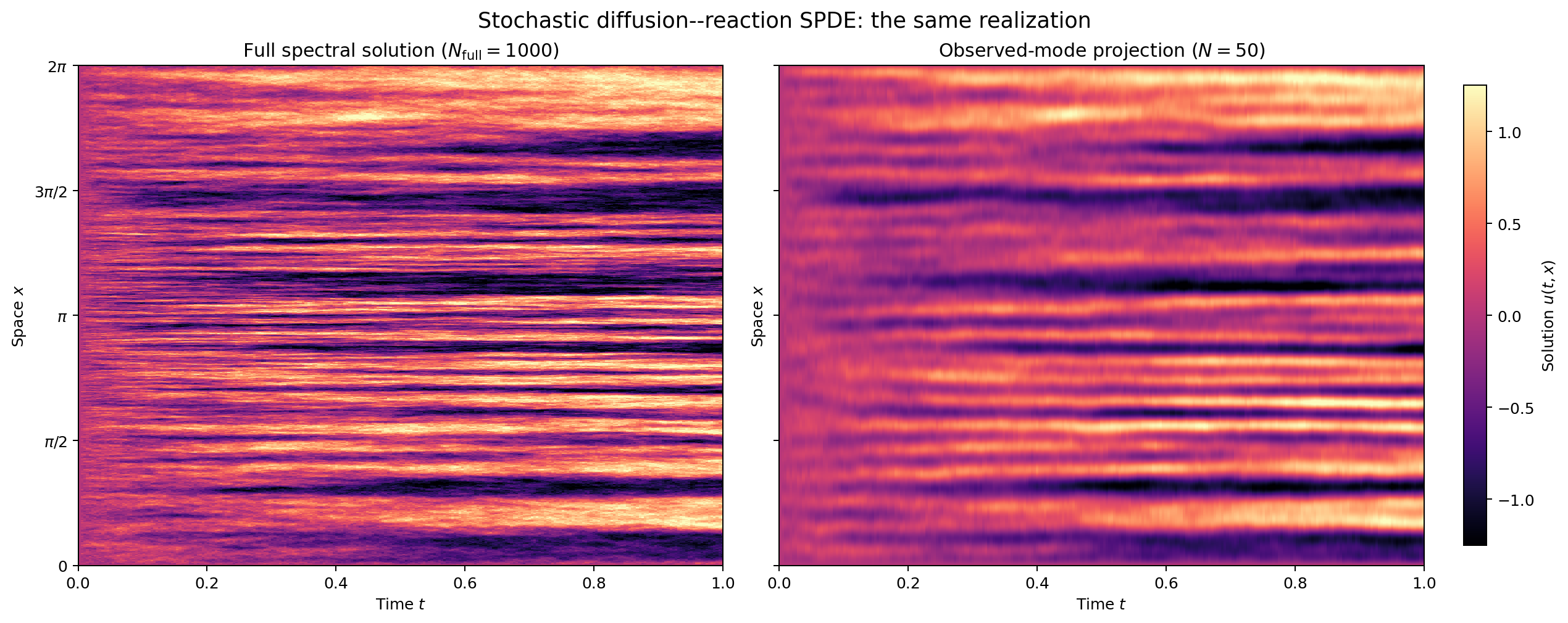}
    \caption{We illustrate the solution of the stochastic reaction--diffusion equation with $\theta(\rvx)=0.001((\rvx-\pi)^2+1)$ and $f(u)=5(u-u^3)$. The numerical trajectory is generated with $N_* = 1000$ Galerkin modes, and the observed reconstruction retains the first $N = 100$ modes of the same trajectory. Both reconstructions satisfy the zero initial condition and homogeneous Dirichlet boundary conditions. Space--time heatmaps of the $1000$-mode Galerkin solution
    and its projection onto the first $100$ modes.}
    \label{fig:SPDE_solution_heatmap}
\end{figure}
Note that \eqref{eq:true_projected_SPDE_paper} involves both $\ru^{N_*}$ and $\ru$; moreover, multiplication by a spatially varying \(\theta\) does not commute with \(P^{N_*}\) and the reaction term $f$ is most likely nonlinear. All of these factors make solution through only $\ru^{N_*}$ impossible.  Therefore, we use the following Galerkin approximation
\[
\sum_{k=1}^{N_*}\tilde\ru_k(t)h_k(x) = \tilde\ru^{N_*}(t, x) \approx \ru^{N_*}(t, x) = \sum_{k=1}^{N_*}\ru_k(t)h_k(x) = P^{N_*}\ru(t, x),
\]
and $\tilde\ru^{N_*}$ is a solution to 
\begin{equation}\label{eq:Galerkin_SPDE_reaction_paper}
\dif\tilde\ru^{N_*}(t, x) = P^{N_*}\big[\theta(x)\Delta\tilde\ru^{N_*}(t, x)\big]\, \dt + P^{N_*}\big[f(\tilde\ru^{N_*}(t, x))\big]\, \dt + \sigma\dif\rw^{N_*}(t, x).
\end{equation}
Then we define the following vectorized notations
\[
\tilde\rvu_{N_*}(t) = \begin{pmatrix}\tilde\ru_1(t) & \cdots & \tilde\ru_{N_*}(t)\end{pmatrix}^{\intercal}, \qquad \Lambda_{N_*} = \operatorname{diag}(\lambda_1, \cdots, \lambda_{N_*}),
\]
and
\[
\rvw_{N_*}(t) = \begin{pmatrix}\rw_1(t) & \cdots & \rw_{N_*}(t) \end{pmatrix}^{\intercal}, \qquad \mQ_{N_*}= \operatorname{diag}(q_1, \cdots, q_{N_*}).
\]
Furthermore we define the matrix $\mG_{N_*} \in \R^{N_* \times N_*}$ as 
\begin{equation}\label{eq:G_matrix_paper}
[\mG_{N_*}(\theta)]_{j, k}=\inp{\theta h_k, h_j}, \qquad 1 \le j, k \le N_*,
\end{equation}
and the vector $\vf_{N_*} \in \R^{N_*}$ as
\begin{equation} \label{eq:F_vector_paper}
\bigl[\vf_{N_*}(\tilde\rvu_{N_*}(t))\bigr]_j = \inp{f(\tilde\ru^{N_*}(t, \cdot)),h_j}, \qquad 1 \le j \le N_*.
\end{equation}
Now we can re-write the Galerkin system in the following vector-matrix form
\begin{equation}\label{eq:SPDE_reaction_vector_paper}
\dif\tilde\rvu_{N_*}(t) = \Bigl(-\mG_{N_*}(\theta)\Lambda_{N_*}\tilde\rvu_{N_*}(t) + \vf_{N_*}(\tilde\rvu_{N_*}(t))\Bigr)\, \dt + \sigma \mQ_{N_*}\dif\rvw_{N_*}(t).
\end{equation}
The projected noise covariance is therefore
\begin{equation}\label{eq:Sigma_N_paper}
\mSigma_{N_*} = \sigma^2\mQ_{N_*}\mQ_{N_*}^{\intercal}.
\end{equation}
\begin{remark}
For each continuous solution path, $P^{N_*}\ru\to\ru$ in $C([0,T];L^2(\xdom))$. Indeed, the path has compact image in $L^2$, and the orthogonal projections are contractions that converge strongly to the identity. Convergence of the Galerkin solution $\tilde\ru^{N_*}$ requires a separate stability and approximation argument. The analysis below uses the exact projected modes, and the experiments use a finite Galerkin solution as a numerical surrogate.
\end{remark}
\begin{remark}\label{rem:c2_req}
To further clarify the requirement of $\theta \in C^2(\xdom)$, we argue that the $C^2$ assumption makes $\Delta(\theta h_j)$ continuous in the weak mode equation. For this pairing alone, $\theta\in H^2(\xdom)$ suffices, since $\theta h_j\in H^2(\xdom)\cap H^1_0(\xdom)$ and $\Delta(\theta h_j)\in L^2(\xdom)$. The finite-dimensional diffusion features require only the integrals $\inp{\psi_i h_k,h_j}$, which are well defined for $\psi_i\in L^2(\xdom)$. We retain the $C^2$ assumptions in Section~\ref{sec:error_analysis} and the cubic B-spline bases in Section~\ref{sec:examples}.
\end{remark}
\section{Learning Framework}\label{sec:learning}
The analysis takes the first $N$ modes of the exact SPDE solution as data. The numerical study instead retains the first $N$ modes of a simulated $N_*$-mode Galerkin trajectory. Section~\ref{sec:error_analysis} analyzes closure of the observed modes for the exact solution.

\subsection{Finite-Mode Observation and Function Approximation}\label{subsec:partial_observation}
We assume that we are only given finitely many modes of $\ru$, i.e.
\begin{equation}\label{eq:observed_state_paper}
\rvu_{N}(t) = \begin{pmatrix}\ru_1(t) & \cdots & \ru_{N}(t)\end{pmatrix}^{\intercal}, \qquad \ru^{N}(t, x) = \sum_{k=1}^{N}\ru_k(t)h_k(x), \quad N < \infty.
\end{equation}
The noise covariance per unit time is $\sigma^2\mI$ for space--time white noise and, in general, is given by
\begin{equation}\label{eq:Sigma_Nobs_paper}
\mSigma_{N} = \sigma^2\mQ_{N}\mQ_{N}^{\intercal}.
\end{equation}
Recall that $\ru^N$ satisfies the original SPDE as
\[
\dif\ru^{N}(t, x) = P^{N}\big[\theta(x)\Delta\ru(t, x)+ f(\ru(t, x))\big]\,\dt + \sigma\,\dif\rw^N(t, x), \quad \rw^N(t, x) = P^N\rw(t, x).
\]
But the diffusion function \(\theta\) is spatially varying and the reaction term \(f\) is most likely nonlinear, the first \(N\) coordinates of the \(\infty\)-mode system are not, in general, a closed \(N\)-mode system.  It is because the unobserved modes enter through both the diffusion coupling and the nonlinear reaction.  However, the learning model assumes we have a closed Galerkin system on the observed \(\ru^{N}\) as
\begin{equation}\label{eq:learning_approximate_SPDE}
\dif\ru^{N}(t, x) \approx P^{N}\big[\theta(x)\Delta\ru^N(t, x)+ f(\ru^N(t, x))\big]\,\dt + \sigma\,\dif\rw^N(t, x).
\end{equation}
It results in a partial-observation error, which will be studied through the dependence on \(N\).  As usual, we start with the approximation of $\theta$ and $f$ in two finite-dimensional hypothesis spaces, i.e.
\[
\gH_n^\theta=\spn\{\psi_1,\ldots,\psi_n\} \quad \text{and} \quad \gH_m^f=\spn\{\phi_1,\ldots,\phi_m\},
\]
with 
\begin{equation}
\label{eq:theta_f_parameterization_paper}
\theta(x) \approx \hat\theta_n(x) = \sum_{i=1}^n \hat{a}_i\psi_i(\rvx), \qquad \hat\va = \begin{pmatrix}\hat{a}_1 & \cdots & \hat{a}_n\end{pmatrix}^{\intercal},
\end{equation}
and
\begin{equation}
\label{eq:f_parameterization_paper}
f(u) \approx \hat{f}_m(u) = \sum_{\ell=1}^m \hat{c}_\ell\phi_\ell(u), \qquad \hat\vc = \begin{pmatrix}\hat{c}_1 & \cdots & \hat{c}_m\end{pmatrix}^{\intercal}.
\end{equation}
Here $\hat\va$ and $\hat\vc$ are solved from minimizing a joint loss, which will be introduced later. From the diffusion basis, we define
\begin{equation}\label{eq:B_Nobs_paper}
[\mB_N(\psi_i) = \mB_{N}^{(i)}]_{jk} = \inp{\psi_i h_k,h_j}, \qquad 1 \le j, k \le N, \qquad 1 \le i \le n.
\end{equation}
The corresponding diffusion features interacting with the SPDE modes and Laplacian operator are given as
\begin{equation}\label{eq:Phi_Nobs_paper}
\vpsi_{N}^{(i)}(t) = -\mB_{N}^{(i)}\Lambda_{N}\rvu_{N}(t), \qquad 1 \le i \le n.
\end{equation}
Similarly from the reaction basis, we define the following
\begin{equation}\label{eq:R_Nobs_paper}
\vphi_{N}^{(j)}(t) = \begin{pmatrix}\inp{\phi_j(\ru^{N}(t, \cdot)), h_1} & \cdots & \inp{\phi_j(\ru^{N}(t, \cdot)), h_{N}}\end{pmatrix}^{\intercal}, \qquad 1 \le j \le m.
\end{equation}
Then we can re-write the approximated SPDE from the learning model \eqref{eq:learning_approximate_SPDE} into this vector form
\[
\dif\rvu_N(t) \approx \vg(\hat\va, \hat\vc; \rvu_N(t))\,\dt + \sigma\mQ_N\dif\rvw_N(t).
\]
Here the projected drift term $\vg$ is given as
\begin{equation}\label{eq:joint_projected_drift_paper}
\vg(\hat\va, \hat\vc; \rvu_N(t)) = \sum_{i = 1}^n\hat{a}_i\vpsi_N^{(i)}(t) + \sum_{j = 1}^m\hat{c}_j\vphi_N^{(j)}(t).
\end{equation}
Apparently such $\vg$ in learning is linear in \(\hat\va\) and \(\hat\vc\).  To simplify the notations, we will now drop the dependence of $\vg$ on $\rvu_N$ as $\rvu_N$ is the implied observed modes from the original SPDE.
\begin{remark}\label{rem:n_N_limits}
    At fixed $N$, the closed model can identify at most $2N-1$ independent diffusion directions (Lemma~\ref{lem:diffusion_resolution}). The asymptotic results in Section~\ref{sec:error_analysis} take $n$ and $m$ fixed and give sufficient conditions on the information and closure residual.
\end{remark}
\subsection{Noise-Informed Likelihood and Identifiability}\label{subsec:likelihood_identifiability}
For the closed finite-dimensional model, the following loss is the negative log-likelihood relative to the zero-drift model whenever the Girsanov density is valid (for example, after stopping on bounded sets). For the exact observed modes we use the same expression as a quasi-likelihood. All stochastic integrals in this loss are It\^o integrals of the individual feature columns, with candidate coefficients entering algebraically
\begin{equation}\label{eq:SPDE_reaction_loss_paper}
\loss(\va,\vc) = \frac12\int_0^T\vg(\va, \vc)^{\intercal}\mSigma_{N}^{-1}\vg(\va, \vc)\, \dt - \int_0^T\vg(\va, \vc)^\intercal\mSigma_N^{-1}\dif\rvu_N(t).
\end{equation}
Expanding the quadratic form gives
\begin{equation}\label{eq:block_loss_paper}
\loss(\va,\vc) = \frac12\va^{\intercal}\mA_{\theta\theta}\va + \va^{\intercal}\mA_{\theta f}\vc + \frac12\vc^{\intercal}\mA_{ff}\vc + \vb_\theta^{\intercal}\va +\vb_f^{\intercal}\vc,
\end{equation}
where $\mA_{\theta\theta} \in \R^{n \times n}$, $\mA_{\theta f} \in \R^{n \times m}$ and $\mA_{ff} \in \R^{m \times m}$ are given as
\begin{align}
(\mA_{\theta\theta})_{i, j} &= \int_0^T\bigl(\vpsi_{N}^{(i)}(t)\bigr)^{\intercal}\mSigma_{N}^{-1}\vpsi_{N}^{(j)}(t)\,\dt, \label{eq:A_theta_theta_paper} \\
(\mA_{\theta f})_{i, j} &= \int_0^T\bigl(\vpsi_{N}^{(i)}(t)\bigr)^{\intercal}\mSigma_{N}^{-1}\vphi_{N}^{(j)}(t)\,\dt, \label{eq:A_theta_f_paper} \\
(\mA_{ff})_{i, j} &= \int_0^T\bigl(\vphi_{N}^{(i)}(t)\bigr)^{\intercal}\mSigma_{N}^{-1}\vphi_{N}^{(j)}(t)\,\dt,\label{eq:A_f_f_paper}
\end{align}
and $\vb_\theta \in \R^{n}, \vb_f \in \R^{m}$ as
\begin{align}
(\vb_\theta)_i&=-\int_0^T\bigl(\vpsi_{N}^{(i)}(t)\bigr)^{\intercal}\mSigma_{N}^{-1}\dif\rvu_{N}(t),\label{eq:b_theta_paper}\\
(\vb_f)_i &=-\int_0^T\bigl(\vphi_{N}^{(i)}(t)\bigr)^{\intercal}\mSigma_{N}^{-1}\dif\rvu_{N}(t).\label{eq:b_f_paper}
\end{align}
Therefore, the joint estimator $(\hat\va, \hat\vc)$ solves the following linear system
\begin{equation}
\label{eq:block_system_paper}
\begin{pmatrix}
\mA_{\theta\theta} & \mA_{\theta f}\\
\mA_{\theta f}^{\intercal} & \mA_{ff}
\end{pmatrix}
\begin{pmatrix}
\va\\
\vc
\end{pmatrix}
+
\begin{pmatrix}
\vb_\theta\\
\vb_f
\end{pmatrix}
=0.
\end{equation}
Whenever the block matrix is invertible, we will have
\begin{equation}
\label{eq:joint_estimator_paper}
\begin{pmatrix}
\hat\va\\
\hat\vc
\end{pmatrix}
=
-
\begin{pmatrix}
\mA_{\theta\theta} & \mA_{\theta f}\\
\mA_{\theta f}^{\intercal} & \mA_{ff}
\end{pmatrix}^{-1}
\begin{pmatrix}
\vb_\theta\\
\vb_f
\end{pmatrix}.
\end{equation}
The invertibility condition has a direct identifiability interpretation.
\begin{lemma}\label{lem:joint_identifiability_paper}
Assume \(\mSigma_{N}\) is symmetric positive definite and let
\[
\mA= \begin{pmatrix}\mA_{\theta\theta} & \mA_{\theta f}\\\mA_{\theta f}^{\intercal} & \mA_{ff}\end{pmatrix}.
\]
Then \(\mA\) is symmetric positive semi-definite.  Moreover, \(\mA\) is positive definite if and only if
\begin{equation}\label{eq:joint_feature_identifiability_paper}
\sum_{i=1}^n v_i\vpsi_{N}^{(i)}(t) + \sum_{j=1}^m w_j\vphi_{N}^{(j)}(t) = 0, \quad\text{for a.e. }t\in[0,T]
\end{equation}
implies
\[
 v_1=\cdots=v_n=0 \quad \text{and} \quad w_1=\cdots=w_m=0.
\]
\end{lemma}
\begin{proof}
By construction $\mA$ is symmetric. For arbitrary \(\vv=\begin{pmatrix}v_1 & \cdots & v_n \end{pmatrix}^{\intercal}\) and \(\vw = \begin{pmatrix}w_1 & \cdots & w_m\end{pmatrix}^{\intercal}\), the definitions of the three blocks give
\[
\begin{pmatrix}\vv\\\vw\end{pmatrix}^{\intercal}\mA\begin{pmatrix}\vv\\\vw\end{pmatrix} = \int_0^T\vg(\vv, \vw)^\intercal\mSigma_N^{-1}\vg(\vv, \vw)\, \dt \ge 0.
\]
Hence \(A\) is at least symmetric positive semi-definite.  Since \(\mSigma_{N}^{-1}\) is positive definite, the quadratic form vanishes exactly when $\vg(\vv, \vw) = \vzero$, i.e.
\[
\begin{pmatrix}\mPsi_N(t) & \mPhi_N(t)\end{pmatrix}\begin{pmatrix}\vv\\\vw\end{pmatrix} = \vzero, \quad\text{for a.e. }t\in[0,T], 
\]
where
\[
\mPsi_N(t) = \begin{pmatrix}\vpsi_N^{(1)} & \cdots & \vpsi_N^{(n)}\end{pmatrix} \quad \text{and} \quad \mPhi_N(t) = \begin{pmatrix} \vphi_N^{(1)} & \cdots & \vphi_N^{(m)}\end{pmatrix}.
\]
Hence \(A\) is positive definite exactly when the only such linear combination is the trivial one, which is the stated joint identifiability condition.
\end{proof}
The result shows that identifiability is determined by the projected, trajectory-dependent diffusion and reaction features, rather than by linear independence of the scalar basis functions alone.  In particular, the off-diagonal block \(A_{\theta f}\) records the interaction between the two families of features and therefore quantifies the extent to which diffusion and reaction information are separated in the observed dynamics.  The next lemma will discuss the resolution limit for the diffusion coefficient.
\begin{lemma}\label{lem:diffusion_resolution}
Let $\mathcal C_{2N}=\operatorname{span}\{\cos(rx/2):0\le r\le 2N\}\subset L^2(\xdom)$, and let $P_{2N}$ denote the $L^2(\xdom)$-orthogonal projection onto $\mathcal C_{2N}$. For $\vv\in\R^n$ write $\psi_\vv=\sum_{i=1}^n v_i\psi_i$. Then, for every path of $\rvu_N$,
\[
\sum_{i=1}^n v_i\vpsi_N^{(i)}(t)=-\mB_N(P_{2N}\psi_\vv)\Lambda_N\rvu_N(t),\qquad [\mB_N(\psi)]_{jk}=\inp{\psi h_k,h_j},
\]
so the diffusion features depend on $\psi_\vv$ only through $P_{2N}\psi_\vv$. Consequently, $\operatorname{rank}\mA_{\theta\theta}\le\dim P_{2N}(\gH^\theta_n)\le 2N+1$. In fact $\operatorname{rank}\mA_{\theta\theta}\le 2N-1$. In particular, if $n>2N-1$, or more generally if some nonzero $\psi\in\gH^\theta_n$ is $L^2(\xdom)$-orthogonal to $\mathcal C_{2N}$, then $\mA_{\theta\theta}$ and $\mA$ are singular for every realization of the data.
\end{lemma}
\begin{proof}
For $1\le j,k\le N$, the identity $\sin\alpha\sin\beta=\tfrac12[\cos(\alpha-\beta)-\cos(\alpha+\beta)]$ gives
\[
\inp{\psi h_k,h_j}=\frac1\pi\int_0^{2\pi}\psi(x)\sin\frac{kx}{2}\sin\frac{jx}{2}\,\dx=\frac1{2\pi}\int_0^{2\pi}\psi(x)\Big[\cos\frac{(k-j)x}{2}-\cos\frac{(k+j)x}{2}\Big]\dx .
\]
Since $|k-j|$ and $k+j$ lie in $\{0,\dots,2N\}$, $\mB_N(\psi)=\vzero$ whenever $\psi\perp\mathcal C_{2N}$; by linearity, $\mB_N(\psi)=\mB_N(P_{2N}\psi)$. As $\psi\mapsto\mB_N(\psi)$ is linear, $\sum_iv_i\mB_N^{(i)}=\mB_N(\psi_\vv)$, which gives the displayed identity. If $P_{2N}\psi_\vv=0$ with $\vv\ne\vzero$, the left-hand side vanishes for all $t$, so $\vv^\intercal\mA_{\theta\theta}\vv=0$, and Lemma~\ref{lem:joint_identifiability_paper} with $\vw=\vzero$ shows that $\mA$ is singular. The kernel of $\vv\mapsto P_{2N}\psi_\vv$ is contained in $\ker\mA_{\theta\theta}$, which gives the rank bound; the sharper bound follows because the matrix entries depend only on differences of cosine moments whose indices have the same parity. The space of such differences has dimension $(N+1-1)+(N-1)=2N-1$, counting the even and odd indices separately. The bound is attained for the multiplication map on $\mathcal C_{2N}$, since the diagonal entries give the differences between index $0$ and each even index, and the adjacent off-diagonal entries give the differences between index $1$ and each remaining odd index. Thus the kernel of the feature map is nontrivial when $n>2N-1$.
\end{proof}
Lemma~\ref{lem:diffusion_resolution} shows that the closed $N$-mode model sees $\theta$ only through its first $2N+1$ cosine coefficients, through the same-parity differences in the proof. Thus $n\le 2N-1$ is necessary for the joint estimator to be unique. The true observed modes do depend on entire function  $\theta$, through the unobserved modes, but the closed model cannot exploit this dependence. The condition is necessary but not sufficient, and invertibility of $\mA$ also requires the trajectory-dependent condition of Lemma~\ref{lem:joint_identifiability_paper}.
\subsection{Sequential Learning}
According to \cite{CialencoGlattHoltz2011, IC2018, cialenco2025estimation}, a diffusion constant can be learned without the need of knowing what the reaction term should be.  We propose the following sequential learning.  We first learn $\hat\theta_s(x)$ from minimizing the loss
\begin{equation}\label{eq:seq_learn_step1}
\loss_{s1}(\va) = \frac12\int_0^T\vg(\va, \vzero)^{\intercal}\mSigma_{N}^{-1}\vg(\va, \vzero)\, \dt - \int_0^T\vg(\va, \vzero)^{\intercal}\mSigma_{N}^{-1}\dif\rvu_{N}(t).
\end{equation}
It results in a simplified quadratic form
\[
\loss_{s1}(\va) = \frac12\va^{\intercal}\mA_{\theta\theta}\va + \vb_\theta^{\intercal}\va,
\]
The first step has a unique minimizer when $\mA_{\theta\theta}\succ0$. Write
\[
\hat\va_s = \argmin_{\va \in \R^n}\loss_{s1}(\va),
\]
we construct a second simplified loss using the learned diffusion function reconstructed from $\hat\va_s$ as follows
\[
\tilde\loss_{s2}(\vc) = \frac12\int_0^T\vg(\hat\va_s, \vc)^{\intercal}\mSigma_{N}^{-1}\vg(\hat\va_s, \vc)\, \dt - \int_0^T\vg(\hat\va_s, \vc)^{\intercal}\mSigma_{N}^{-1}\dif\rvu_{N}(t).
\]
Simplifying, we have the following quadratic form
\[
\tilde\loss_{s2}(\vc) = \frac12\hat\va_s^{\intercal}\mA_{\theta\theta}\hat\va_s + \hat\va_s^{\intercal}\mA_{\theta f}\vc + \frac12\vc^{\intercal}\mA_{ff}\vc + \vb_\theta^{\intercal}\hat\va_s + \vb_f^{\intercal}\vc.
\]
Because $\hat\va_s$ is considered fixed with respect to $\vc$, we have the following loss (equivalent up to some constants to $\tilde\loss_{s2}$)
\begin{equation}\label{eq:seq_learn_step2}
\loss_{s2}(\vc) = \frac12\vc^{\intercal}\mA_{ff}\vc + \big(\mA_{\theta f}^\intercal\hat\va_s + \vb_f)^\intercal\vc.
\end{equation}
When $\mA_{ff}\succ0$, the second step has the unique minimizer
\[
\hat\vc_s = \argmin_{\vc \in \R^m}\loss_{s2}(\vc).
\]
Notice that $\hat\va_s$ is solved without the reaction term but $\hat\vc_s$ is solved using the values from $\hat\va_s$.  Therefore, we have two sets of estimators
\[
(\hat\theta(x), \hat{f}(u)) = (\sum_{i = 1}^n\hat{a}_i\psi_i(x), \sum_{j = 1}^m\hat{c}_j\phi_j(u)), \quad \text{from minimizing \eqref{eq:SPDE_reaction_loss_paper}},
\]
and
\[
(\hat\theta_s(x), \hat{f}_s(u)) = (\sum_{i = 1}^n\hat{a}_{s, i}\psi_i(x), \sum_{j = 1}^m\hat{c}_{j, s}\phi_j(u)), \quad \text{from minimizing \eqref{eq:seq_learn_step1} and \eqref{eq:seq_learn_step2}}.
\]
We will compare the performance of these two sets of estimators in details in Section \ref{sec:compare_learn}.
\subsection{Performance Measures}
We provide two sets of performance measures.  The first one, we will measure the difference between $\theta$ and $\hat\theta$ using the normal $L^2$ norm
\[
\norm{\theta - \hat\theta}^2_{L^2(\xdom)} = \int_{\xdom}\abs{\theta(x) - \hat\theta(x)}^2\,\dx.
\]
Meanwhile for comparing $f$ and $\hat{f}$, we use a weighted $L^2$-norm based on an observation data-driven distribution as follows
\begin{equation}\label{eq:l2rho_4_f}
\norm{f - \hat{f}}^2_{L^2(\rho)} = \int_{\text{supp}(\rho)}\abs{f(y) - \hat{f}(y)}^2\,\dif\rho(y), \quad \rho(y) = \frac{1}{T|\xdom|}\int_{t = 0}^T\int_{x \in \xdom}\delta_{\ru^N(t, x)}(y) \, \dx\dt.
\end{equation}
Here $\ru^N(t, x)$ is only one realization and $\text{supp}(\rho) = [y_{\min}^N, y_{\max}^N]$ with
\[
y_{\min}^N = \min_{t \in [0, T], x \in \bar\xdom}\ru^N(t, x) \quad \text{and} \quad y_{\max}^N = \max_{t \in [0, T], x \in \bar\xdom}\ru^N(t, x).
\]
In the numerical implementation the diffusion basis is defined on $\xdom$, and the reaction basis can be chosen on the observed range $[y_{\min}^N,y_{\max}^N]$. The continuous-time martingale results below use fixed bases. Choosing the reaction knots from the same full observation path can make its feature columns anticipative, so those results do not directly cover that choice.  
%
%
%
\section{Error Analysis}\label{sec:error_analysis}
We analyze the continuous-time joint estimator when the data are the first $N$ modes of the SPDE solution. The learning of $\theta$ and $f$ replaces $\ru$ by $\ru^N$, hence it omits the contribution of the unobserved modes.  We explore the possible decomposition of the path-wise error into a projected closure residual and a martingale in order to derive block-wise bounds and sufficient conditions for convergence.
\subsection{Setting, Notation, and Assumptions}\label{subsec:error_setting}
We stack the two coefficient vectors and the two families of features of Section~\ref{sec:learning}, as follows
\[
d=n+m,\qquad \vp=\begin{pmatrix}\va\\ \vc\end{pmatrix}\in\R^d,\qquad \mFeat_N(t)=\begin{pmatrix}\mPsi_N(t) & \mPhi_N(t)\end{pmatrix}\in\R^{N\times d},
\]
where
\[
\mPsi_N(t) = \begin{pmatrix}\vpsi_N^{(1)}(t) & \cdots & \vpsi_N^{(n)}(t) \end{pmatrix} \quad \text{of \eqref{eq:Phi_Nobs_paper}}\quad \text{and} \quad \mPhi_N(t) = \begin{pmatrix}\vphi_N^{(1)}(t) & \cdots & \vphi_N^{(m)}(t) \end{pmatrix} \quad \text{of \eqref{eq:R_Nobs_paper}}.
\]
The projected drift \eqref{eq:joint_projected_drift_paper} is then simply $\vg(\va,\vc)=\mFeat_N(t)\vp$, and the block matrix $\mA$ of Lemma~\ref{lem:joint_identifiability_paper} and the vector $\vb=(\vb_\theta^\intercal,\vb_f^\intercal)^\intercal$ of \eqref{eq:block_system_paper} become
\[
\mA=\int_0^T\mFeat_N^\intercal(t)\mSigma_N^{-1}\mFeat_N(t)\,\dt,\qquad \vb=\int_0^T\mFeat_N^\intercal(t)\mSigma_N^{-1}\,\dif\rvu_N(t).
\]
On the event $\{\mA\succ0\}$ the joint estimator \eqref{eq:joint_estimator_paper} is therefore
\begin{equation}\label{eq:estimator_compact}
\hat\vp=-\mA^{-1}\vb=\mA^{-1}\int_0^T\mFeat_N(t)^\intercal\mSigma_N^{-1}\,\dif\rvu_N(t).
\end{equation}
We call $\mA$ the \emph{information matrix}.  It is the Hessian of the loss \eqref{eq:block_loss_paper}, and the terminal bracket of the score martingale in Theorem~\ref{thm:error_representation}.

For $\R^N$-valued processes $\rvx, \rvy$ on $[0,T]$ we use the inner product and norm
\[
\inp{\rvx, \rvy}_{\mSigma,T}=\int_0^T \rvx(t)^\intercal\mSigma_N^{-1}\rvy(t)\,\dt,\qquad \norm{\rvx}_{\mSigma,T}^2=\inp{\rvx, \rvx}_{\mSigma,T}.
\]
The quadratic part of the loss uses this norm, with $\vp^\intercal\mA\vp=\norm{\mFeat_N\vp}^2_{\mSigma,T}$.  We write $\Pi_N$ for the orthogonal projection, in this inner product, onto the span of the feature paths $\{\mFeat_N(\cdot)\vp:\vp\in\R^d\}$.  For a symmetric positive definite matrix $\mS$ we write $\norm{\vx}_{\mS}=(\vx^\intercal\mS\vx)^{1/2}$.  A norm without subscript is the Euclidean norm of a vector, the spectral norm of a matrix, or the $L^2(\xdom)$ norm of a function.

\begin{assumption}\label{ass:model}
$\theta\in C^2(\bar\xdom)$ with $\theta\ge\theta_0>0$; $f$ is locally Lipschitz with polynomial growth; $\sigma>0$ and $q_k>0$ for all $k$. The adapted solution $\ru$ has paths in $C([0,T];C_0(\bar\xdom))$, and for every $j\in\mathbb N$ the mode $\ru_j(t)=\inp{\ru(t, \cdot),h_j}$ satisfies
\begin{equation}\label{eq:mode_equation}
\ru_j(t)=\int_0^t\Big(\inp{\ru(s, \cdot),\Delta(\theta h_j)}+\inp{f(\ru(s, \cdot)),h_j}\Big)\,\dif s+\sigma q_j\rw_j(t),\qquad t\in[0,T].
\end{equation}
\end{assumption}
The pairing $\inp{\ru(t, \cdot),\Delta(\theta h_j)}$ defines the weak diffusion term. Section~\ref{sec:model} discusses existence under a one-sided Lipschitz condition on $f$.

\begin{assumption}\label{ass:wellspecified}
The basis functions are deterministic, with $\psi_i\in C^2(\bar\xdom)$ and $\phi_\ell\in C(\R)$. There are fixed coefficients $\va^*\in\R^n$, $\vc^*\in\R^m$ such that $\theta=\sum_i a^*_i\psi_i$ on $\xdom$ and $f=\sum_\ell c^*_\ell\phi_\ell$ on an interval containing all values of $\ru$ and of $\ru^N$ on $[0,T]\times\bar\xdom$.  Set $\vp^* = \begin{pmatrix}(\va^*)^\intercal & (\vc^*)^\intercal)\end{pmatrix}^\intercal$.
\end{assumption}
If the hypothesis spaces are misspecified, the error identity still holds for a fixed reference vector after adding the difference between the two closed drifts at the true functions and at the reference functions to the closure residual.

\subsection{The Error Identity: Closure Bias plus Noise}\label{subsec:error_identity}
The closed model \eqref{eq:learning_approximate_SPDE} replaces $\ru$ by $\ru^N$ inside the drift.  The \emph{closure residual} $\vr_N(t)\in\R^N$ records what is lost by this replacement:
\begin{equation}\label{eq:residual}
[\vr_N(t)]_j=\underbrace{\inp{\ru(t, \cdot) - \ru^N(t, \cdot),\,\Delta(\theta h_j)}}_{[\vr^\theta_N(t)]_j}+\underbrace{\inp{f(\ru(t, \cdot)) - f(\ru^N(t, \cdot)),\,h_j}}_{[\vr^f_N(t)]_j},\qquad 1\le j\le N.
\end{equation}
The diffusion part $\vr^\theta_N$ is the formal term $\inp{\theta\Delta\sum_{k>N}\ru_k(t)h_k,h_j}$, written so that it is well defined.  Equivalently,
\[
[\vr^\theta_N(t)]_j=-\sum_{k>N}\lambda_k\ru_k(t)\inp{\theta h_k,h_j},
\]
which shows how the unobserved modes leak into the observed ones through the off-diagonal entries of multiplication by $\theta$.  The reaction part $\vr^f_N$ is the difference between the reaction evaluated on the full solution and on its truncation.

\begin{lemma}\label{lem:observed_dynamics}
Under Assumptions~\ref{ass:model} and~\ref{ass:wellspecified},
\[
\dif\rvu_N(t)=\big(\mFeat_N(t)\vp^*+\vr_N(t)\big)\,\dt+\sigma\mQ_N\,\dif\rvw_N(t).
\]
\end{lemma}
\begin{proof}
Split $\ru=\ru^N+(\ru-\ru^N)$ in \eqref{eq:mode_equation}.  By Green's formula, $\inp{h_k,\Delta(\theta h_j)}=\inp{\Delta h_k,\theta h_j}=-\lambda_k\inp{\theta h_k,h_j}$, so
\[
\inp{\ru^N(t, \cdot),\Delta(\theta h_j)}=-\sum_{k=1}^N\lambda_k\ru_k(t)\inp{\theta h_k,h_j}=-\big[\mB_N(\theta)\Lambda_N\rvu_N(t)\big]_j=\big[\mPsi_N(t)\va^*\big]_j .
\]
The last step uses Assumption~\ref{ass:wellspecified} and the linearity of $\psi\mapsto\mB_N(\psi)$, which give $\mB_N(\theta)=\sum_ia^*_i\mB_N^{(i)}$.  Likewise $\inp{f(\ru^N(t, \cdot)),h_j}=[\mPhi_N(t)\vc^*]_j$.  The remaining terms are exactly $[\vr_N(t)]_j$.
\end{proof}

\begin{theorem}\label{thm:error_representation}
Under Assumptions~\ref{ass:model} and~\ref{ass:wellspecified}, on the event $\{\mA\succ0\}$,
\begin{equation}\label{eq:error_representation}
\hat\vp-\vp^*=\underbrace{\mA^{-1}\vbias_N}_{\text{closure bias}}+\underbrace{\mA^{-1}\mathcal M_T}_{\text{noise term}},
\qquad
\vbias_N=\int_0^T\mFeat_N^\intercal(t)\mSigma_N^{-1}\vr_N(t)\,\dt,
\qquad
\mathcal M_t=\frac1\sigma\int_0^t\mFeat_N(s)^\intercal\mQ_N^{-1}\,\dif\rvw_N(s).
\end{equation}
The process $\mathcal M$ is a continuous local martingale with matrix quadratic variation
\[
\inp{\mathcal M}_t = \int_0^t\mFeat_N^\intercal(s)\mSigma_N^{-1}\mFeat_N(s)\,\ds;
\]
in particular $\inp{\mathcal M}_T=\mA$.  Moreover, $\mFeat_N(t)\mA^{-1}\vbias_N = \Pi_N\vr_N(t)$, and
\begin{equation}\label{eq:bias_projection}
\norm{\mA^{-1}\vbias_N}_{\mA}=\norm{\Pi_N\vr_N}_{\mSigma,T}\le\norm{\vr_N}_{\mSigma,T}.
\end{equation}
\end{theorem}
\begin{proof}
Recall that $\mQ_N$ is diagonal, hence $\mQ_N^{\intercal} = \mQ_N$.  Insert Lemma~\ref{lem:observed_dynamics} into \eqref{eq:estimator_compact}:
\[
\hat\vp=\mA^{-1}\Big(\int_0^T\mFeat_N^\intercal(t)\mSigma_N^{-1}\mFeat_N(t)\,\dt\Big)\vp^*+\mA^{-1}\vbias_N+\mA^{-1}\int_0^T\mFeat_N^\intercal(t)\mSigma_N^{-1}\sigma\mQ_N\,\dif\rvw_N(t).
\]
The first term is $\vp^*$.  Since $\mSigma_N=\sigma^2\mQ_N\mQ_N^\intercal = (\sigma\mQ_N)^2$, we have $\mSigma_N^{-1}\sigma\mQ_N=(\sigma\mQ_N)^{-1}$, so the last term is $\mA^{-1}\mathcal M_T$.  The features are continuous and adapted, so $\mathcal M_t$ is a continuous local martingale, and its quadratic variation is
\[
\sigma^{-2}\int_0^t\mFeat_N^\intercal(s)\mQ_N^{-2}\mFeat_N(s)\, \ds = \int_0^t\mFeat_N^\intercal(s)\mSigma_N^{-1}\mFeat_N(s)\, \ds.
\]
For \eqref{eq:bias_projection}, recall that $\Pi_N\vr_N(t)$ is the feature path $\mFeat_N(t)\bm{q}$ closest to $\vr_N(t)$ in $\norm{\cdot}_{\mSigma,T}$.  The normal equations of this least-squares problem are $\mA\bm{q}=\vbias_N$, so $\Pi_N\vr_N(t) = \mFeat_N(t)\mA^{-1}\vbias_N$ and
\[
\norm{\Pi_N\vr_N}_{\mSigma,T}^2 = \vbias_N^\intercal\mA^{-1}\vbias_N = \norm{\mA^{-1}\vbias_N}_{\mA}^2 .
\]
The inequality holds because an orthogonal projection does not increase the norm.
\end{proof}

\begin{remark}\label{rem:bias_variance}
For $M$ independent and identically distributed trajectories at fixed $N,T$, the information matrices, closure scores and martingale scores add. If $\E[\mA]$ is positive definite, $\E[\norm{\mA}]$ and $\E[\norm{\vbias_N}]$ are finite, the law of large numbers gives a limiting closure contribution $(\E[\mA])^{-1}\E[\vbias_N]$. The pooled martingale contribution is $\mathcal{O}_{\mathbb P}(M^{-1/2})$ ($\mathcal{O}_{\mathbb P}$: big-$O$ in probability) by the martingale isometry and the bound on $\E[\norm{\mA}]$.
\end{remark}

\subsection{Separating the Diffusion and Reaction Errors}\label{subsec:block_bounds}
On $\{\mA\succ0\}$, define the Schur complements
\[
\mS_\theta=\mA_{\theta\theta}-\mA_{\theta f}\mA_{ff}^{-1}\mA_{\theta f}^\intercal,\qquad
\mS_f=\mA_{ff}-\mA_{\theta f}^\intercal\mA_{\theta\theta}^{-1}\mA_{\theta f}.
\]
They have a direct interpretation: $\mS_\theta$ is the information about $\theta$ that remains after the reaction has been fitted, and $\mS_f$ is the information about $f$ that remains after the diffusion has been fitted.  Since $\mA\succ0$ if and only if $\mA_{ff}\succ0$ and $\mS_\theta\succ0$, the eigenvalues $\lambda_{\min}(\mS_\theta)$ and $\lambda_{\min}(\mS_f)$ are quantitative versions of the identifiability condition of Lemma~\ref{lem:joint_identifiability_paper}.

\begin{proposition}\label{prop:block_bounds}
On $\{\mA\succ0\}$,
\[
\norm{\hat\va-\va^*}\le\frac{\norm{\Pi_N\vr_N}_{\mSigma,T}+\norm{\mathcal M_T}_{\mA^{-1}}}{\lambda_{\min}(\mS_\theta)^{1/2}},
\qquad
\norm{\hat\vc-\vc^*}\le\frac{\norm{\Pi_N\vr_N}_{\mSigma,T}+\norm{\mathcal M_T}_{\mA^{-1}}}{\lambda_{\min}(\mS_f)^{1/2}}.
\]
\end{proposition}
\begin{proof}
For $\vx=(\vx_a,\vx_c)$, completing the square gives
\[
\vx^\intercal\mA\vx=\vx_a^\intercal\mS_\theta\vx_a+(\vx_c+\mA_{ff}^{-1}\mA_{\theta f}^\intercal\vx_a)^\intercal\mA_{ff}(\vx_c+\mA_{ff}^{-1}\mA_{\theta f}^\intercal\vx_a)\ge\lambda_{\min}(\mS_\theta)\norm{\vx_a}^2,
\]
and symmetrically $\vx^\intercal\mA\vx\ge\lambda_{\min}(\mS_f)\norm{\vx_c}^2$.  Apply this to $\vx=\hat\vp-\vp^*$, and bound $\norm{\hat\vp-\vp^*}_{\mA}$ by the triangle inequality, \eqref{eq:error_representation} and \eqref{eq:bias_projection}, using $\norm{\mA^{-1}\mathcal M_T}_{\mA}=\norm{\mathcal M_T}_{\mA^{-1}}$.
\end{proof}

\begin{remark}\label{rem:L2rho}
The reaction block $\mA_{ff}$ is closely related to the error measure used in the experiments.  If $\mQ_N=\mI$, then for $f_{\vc}=\sum_\ell c_\ell\phi_\ell$,
\[
\vc^\intercal\mA_{ff}\vc=\frac1{\sigma^2}\int_0^T\norm{P^Nf_{\vc}(\ru^N(t, \cdot))}^2\dt\le\frac{2\pi T}{\sigma^2}\norm{f_{\vc}}^2_{L^2(\rho)},
\]
where $\rho$ and the $\norm{\cdot}_{L^2(\rho)}$ are given by \eqref{eq:l2rho_4_f}.  When the loss from $P^N$ is negligible, $\frac{\sigma^2}{2\pi T}\mA_{ff}$ is the Gram matrix of $\{\phi_\ell\}$ in $L^2(\rho)$.  A lower bound on $\mS_f/T$ additionally requires quantitative control of the projection onto the observed modes and of the overlap with the diffusion feature paths.
\end{remark}
\subsection{Controlling the Noise Term}\label{subsec:noise_term}
We bound the martingale score by mixing its exponential supermartingales against a Gaussian density \cite{delaPenaLaiShao2009,AbbasiYadkori2011}.

\begin{lemma}\label{lem:self_normalized}
Let $\mV\in\R^{d\times d}$ be deterministic and positive definite, and $\delta\in(0,1)$.  Then
\[
\mathbb P\Big(\norm{\mathcal M_T}^2_{(\mA+\mV)^{-1}}\ge2\log\big(\frac{\det(\mA+\mV)^{1/2}}{\delta\,\det(\mV)^{1/2}}\big)\Big)\le\delta .
\]
Consequently, on the event $\{\mA\succeq\mV\}$ and outside an event of probability at most $\delta$,
\[
\norm{\mathcal M_T}^2_{\mA^{-1}}\le2\log\big(\det(\mI+\mV^{-1/2}\mA\mV^{-1/2})\big)+4\log\frac1\delta .
\]
In particular, for $\mV=\nu\mI$, $\norm{\mathcal M_T}^2_{\mA^{-1}}\le2d\log\big(1+\lambda_{\max}(\mA)/\nu\big)+4\log(1/\delta)$.
\end{lemma}
\begin{proof}
For $\vv\in\R^d$, $\vv^\intercal\mathcal M_t$ is a continuous local martingale with quadratic variation $\vv^\intercal\inp{\mathcal M}_t\vv$.  Hence $Z_t(\vv)=\exp\big(\vv^\intercal\mathcal M_t-\tfrac12\vv^\intercal\inp{\mathcal M}_t\vv\big)$ is a nonnegative continuous local martingale with $Z_0=1$, therefore a supermartingale, and $\E[Z_T(\vv)] \le 1$.  Let $\gamma_{\mV}$ be the density of $\mathcal N(0,\mV^{-1})$.  By Tonelli's theorem, the mixture $\bar Z_T=\int Z_T(\vv)\gamma_{\mV}(\vv)\,\dif\vv$ satisfies $\E[\bar Z_T] \le 1$, and the Gaussian integral evaluates to
\[
\bar Z_T=\frac{\det(\mV)^{1/2}}{\det(\mA+\mV)^{1/2}}\exp\Big(\tfrac12\norm{\mathcal M_T}^2_{(\mA+\mV)^{-1}}\Big).
\]
Markov's inequality $\mathbb P(\bar Z_T\ge1/\delta)\le\delta$ is the first claim.  On $\{\mA\succeq\mV\}$ we have $\mA+\mV\preceq2\mA$, hence $\mA^{-1}\preceq2(\mA+\mV)^{-1}$, which gives the second claim.  The third follows from $\det(\mI+\bm{Y})\le(1+\lambda_{\max}(\bm{Y}))^d$ for positive semi-definite $\bm{Y}$.
\end{proof}
\subsection{Consistency and Asymptotic Normality}\label{subsec:consistency}
Combining Proposition~\ref{prop:block_bounds} with Lemma~\ref{lem:self_normalized} gives consistency under conditions that involve only the information matrix and the projected closure residual.  We consider a sequence of observation regimes $(N,T)$, with the dimensions $n$ and $m$ of the hypothesis spaces fixed.  On singular events define the estimator arbitrarily and interpret $\lambda_{\min}(\mA)^{-1}$ as $+\infty$. All quantities $\mA$, $\mS_\theta$, $\mS_f$, $\vr_N$, $\Pi_N$, $\hat\vp$ depend on the regime, and all limits and stochastic orders below are taken along the sequence.

\begin{theorem}[Consistency]\label{thm:consistency}
Let Assumptions~\ref{ass:model} and~\ref{ass:wellspecified} hold, and suppose that, along the sequence of regimes,
\begin{enumerate}
\item[(C0)] $\lambda_{\min}(\mA)^{-1}$ is bounded in probability;
\item[(C1)] $\lambda_{\min}(\mS_{\theta})\to\infty$ in probability;
\item[(C2)] $\norm{\Pi_N\vr_N}^2_{\mSigma,T}\big/\lambda_{\min}(\mS_{\theta})\to0$ in probability;
\item[(C3)] $\log\big(1+\lambda_{\max}(\mA)\big)\big/\lambda_{\min}(\mS_{\theta})\to0$ in probability.
\end{enumerate}
Then $\hat\va\to\va^*$ in probability, and
\[
\norm{\hat\va-\va^*}= \mathcal{O}_{\mathbb P}\Bigg(\frac{\norm{\Pi_N\vr_N}_{\mSigma,T}+\sqrt{\log\big(e+\lambda_{\max}(\mA)\big)}}{\lambda_{\min}(\mS_{\theta})^{1/2}}\Bigg).
\]
The same holds for $\hat\vc$ with $\mS_{\theta}$ replaced by $\mS_{f}$ in (C1)--(C3).
\end{theorem}
\begin{proof}
Fix $\varepsilon>0$.  By (C0) there is a deterministic $\nu>0$ with $\mathbb P(\mA\not\succeq\nu\mI)<\varepsilon$ for all sufficiently late regimes in the sequence.  Apply Lemma~\ref{lem:self_normalized} with $\mV=\nu\mI$ and $\delta=\varepsilon$, and use $1+x/\nu\le(1+x)\max(1,1/\nu)$: outside an event of probability at most $2\varepsilon$,
\[
\norm{\mathcal M_{T}}^2_{\mA^{-1}}\le2d\log\big(1+\lambda_{\max}(\mA)\big)+2d\log\max(1,1/\nu)+4\log(1/\varepsilon).
\]
Insert this into Proposition~\ref{prop:block_bounds}.  The right-hand side is the stated $\mathcal{O}_{\mathbb P}$ bound, and it tends to zero in probability by (C1)--(C3).  The argument for $\hat\vc$ is identical.
\end{proof}

When the closure bias is negligible, the error is asymptotically pure noise, and its law can be identified.

\begin{corollary}[Asymptotic normality]\label{cor:normality}
Let Assumptions~\ref{ass:model} and~\ref{ass:wellspecified} hold.  Suppose that $\norm{\Pi_N\vr_N}_{\mSigma,T}\to0$ in probability, and that there are deterministic positive definite matrices $\mD=\mD_{N,T}$ with $\mD^{-1/2}\mA\mD^{-1/2}\to\mI$ in probability.  Then $\mD^{1/2}(\hat\vp-\vp^*)\Rightarrow\mathcal N(0,\mI_d)$.
\end{corollary}
\begin{proof}
By \eqref{eq:error_representation},
\[
\mD^{1/2}(\hat\vp-\vp^*)=(\mD^{-1/2}\mA\mD^{-1/2})^{-1}\big(\mD^{-1/2}\vbias_N+\mD^{-1/2}\mathcal M_{T}\big).
\]
The bias part is $o_{\mathbb P}(1)$, since $\norm{\mD^{-1/2}\vbias_N}\le\norm{\mD^{-1/2}\mA^{1/2}}\,\norm{\Pi_N\vr_N}_{\mSigma,T}$ and the first factor tends to $1$.  For the noise part, $\mD^{-1/2}\mathcal M_{T}$ is a continuous local martingale evaluated at $T$ whose quadratic variation $\mD^{-1/2}\mA\mD^{-1/2}$ converges in probability to $\mI$, so it converges in law to $\mathcal N(0,\mI_d)$ by the central limit theorem for continuous martingales \cite{liptser2001statistics, KutoyantsBook2004}.  Slutsky's lemma concludes.
\end{proof}
The conclusion is convergence in distribution of the normalized error. Convergence of its covariance also requires moment control, for example uniform integrability of the squared norm of the normalized error.
\section{Examples}\label{sec:examples}
We present a series of examples to demonstrate the effectiveness and efficiency of our learning algorithms.  We also tested empirically the convergence rate in $N$ and empirical variance.  Moreover, we tested the convergence of $\hat\theta \rightarrow \theta$ and $\hat{f} \rightarrow f$ in terms of $M$ and $T$ as they provide another way of conducting model selection.

We illustrate the proposed learning framework using the stochastic diffusion--reaction model
\[
    \theta(x)=0.001\bigl((x-\pi)^2+1\bigr),
    \qquad f(u)=5(u-u^3),
    \qquad \sigma=0.2,
\]
unless stated otherwise. Trajectories are simulated using $N_*=800$ Galerkin modes and time step $\Delta t=10^{-3}$. Both functions are approximated using six cubic B-spline basis functions. With $n=6$, the necessary condition $n\le 2N-1$ of Lemma~\ref{lem:diffusion_resolution} holds for every $N\ge4$, in particular for all values of $N$ considered below. We write $N$ for the number of observed modes, $M$ for the number of independent trajectories used in each estimate, and $R$ for the number of independent Monte Carlo repetitions.
\subsection{Joint Learning versus Sequential Learning}\label{sec:compare_learn}
We compare the joint and sequential estimators for $T=1$, $M=1$, and $N\in\{100,200,400\}$.
\begin{figure}[htbp]
    \centering
    \includegraphics[width=0.9\linewidth]{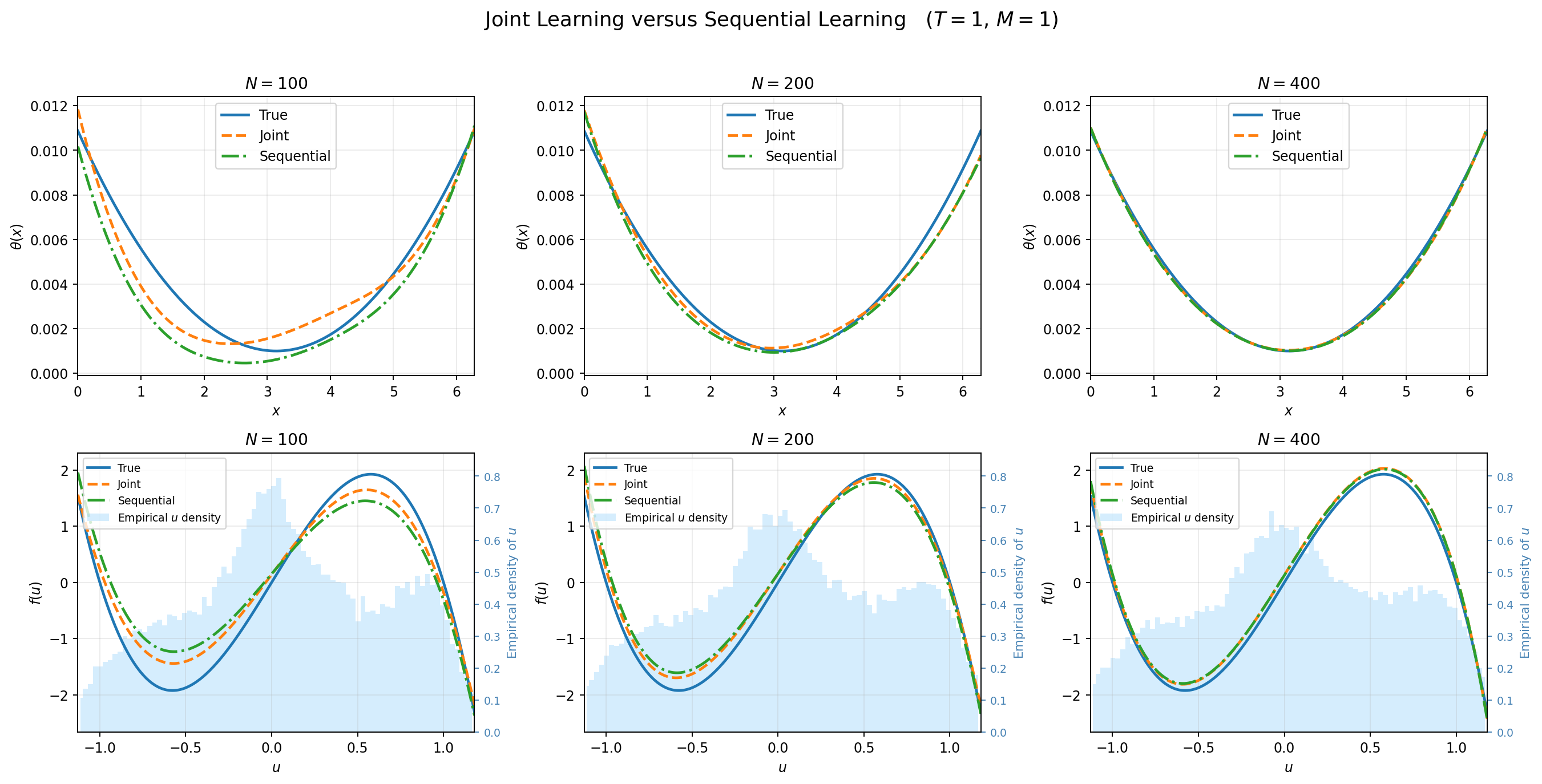}
    \caption{Joint and sequential estimates of $\theta$ (upper row) and $f$ (lower row) for increasing $N$. The light-blue background shows the empirical distribution of the observed state values $\ru^N(t,x)$, rescaled for display.}
    \label{fig:Joint_vs_Sequential}
\end{figure}
Figure~\ref{fig:Joint_vs_Sequential} shows improved recovery of both functions as $N$ increases. The joint method is generally more accurate at smaller $N$, while the two methods produce similar estimates at $N=400$. The background distribution indicates which state values contribute most frequently to reaction learning.

\begin{table}[htbp]
    \centering
    \small
    \caption{Estimation errors for joint and sequential learning of the stochastic Allen--Cahn equation ($T=1$, $M=1$).}
    \label{tab:SPDE_errors_41}
    \begin{tabular}{ccrr}
        \hline
        $N$ & Method & $E_{\theta}$ & $E_f$ \\
        \hline
        100 & Joint & $4.838\times 10^{-6}$ & $8.238\times 10^{-2}$ \\
        100 & Sequential & $1.117\times 10^{-5}$ & $1.862\times 10^{-1}$ \\
        200 & Joint & $1.365\times 10^{-6}$ & $3.037\times 10^{-2}$ \\
        200 & Sequential & $1.780\times 10^{-6}$ & $5.303\times 10^{-2}$ \\
        400 & Joint & $1.033\times 10^{-7}$ & $2.311\times 10^{-2}$ \\
        400 & Sequential & $1.073\times 10^{-7}$ & $2.463\times 10^{-2}$ \\
        \hline
    \end{tabular}
\end{table}

\subsection{Model Selection}\label{sec:model_selection}
To assess recovery of a vanishing reaction, we generate data with $f\equiv0$ but fit both $\theta$ and $f$ without imposing this restriction.
\begin{figure}[htbp]
    \centering
    \includegraphics[width=0.9\linewidth]{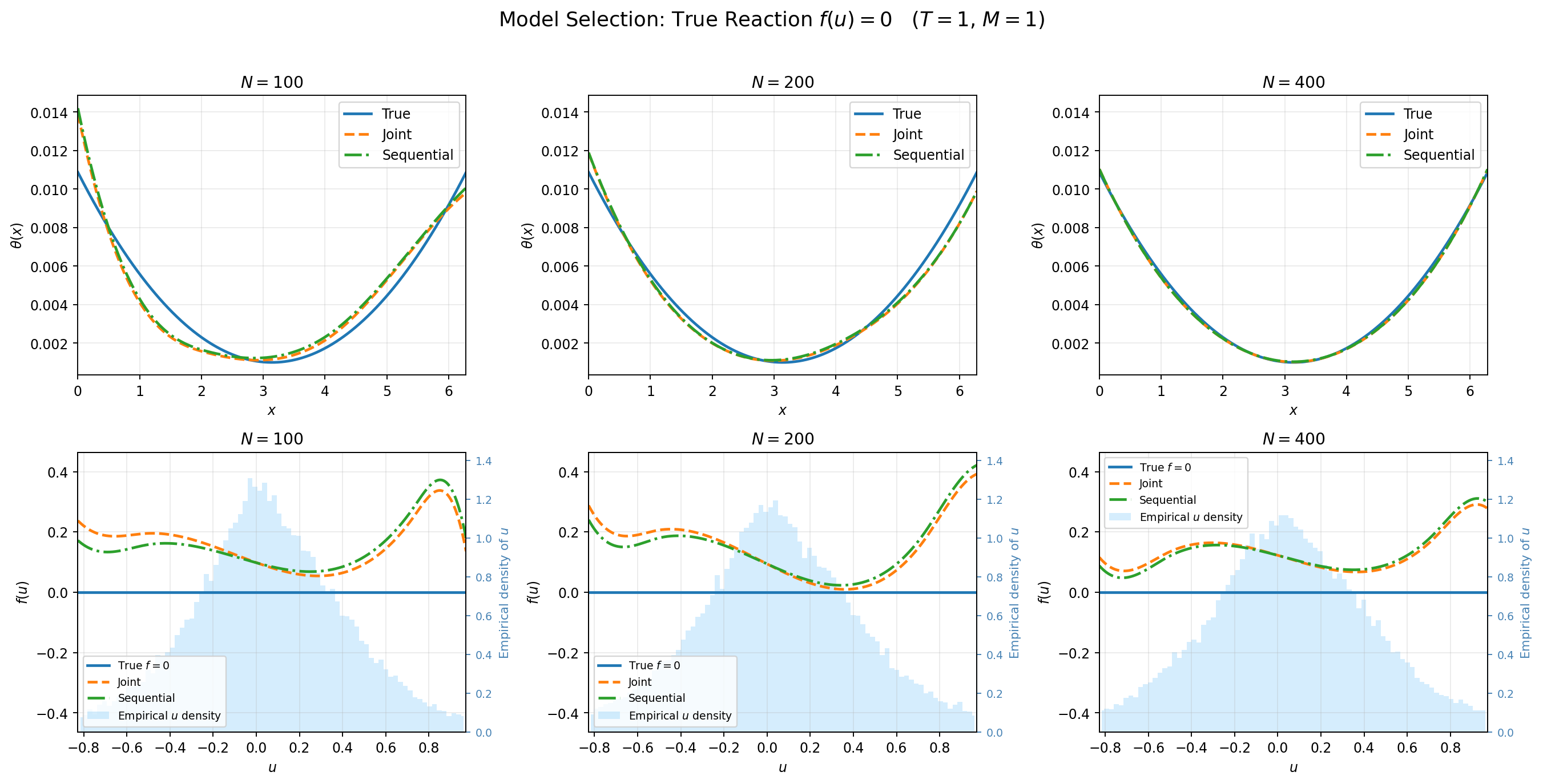}
    \caption{Estimation when the true reaction is $f\equiv0$, with $T=1$ and $M=1$. The light-blue background shows the empirical distribution of $\ru^N(t,x)$, rescaled for display.}
    \label{fig:Model_selection_T1}
\end{figure}
At $T=1$, Figure~\ref{fig:Model_selection_T1} shows accurate recovery of $\theta$ for larger $N$, but the estimated reaction remains visibly nonzero.
\begin{figure}[htbp]
    \centering
    \includegraphics[width=0.9\linewidth]{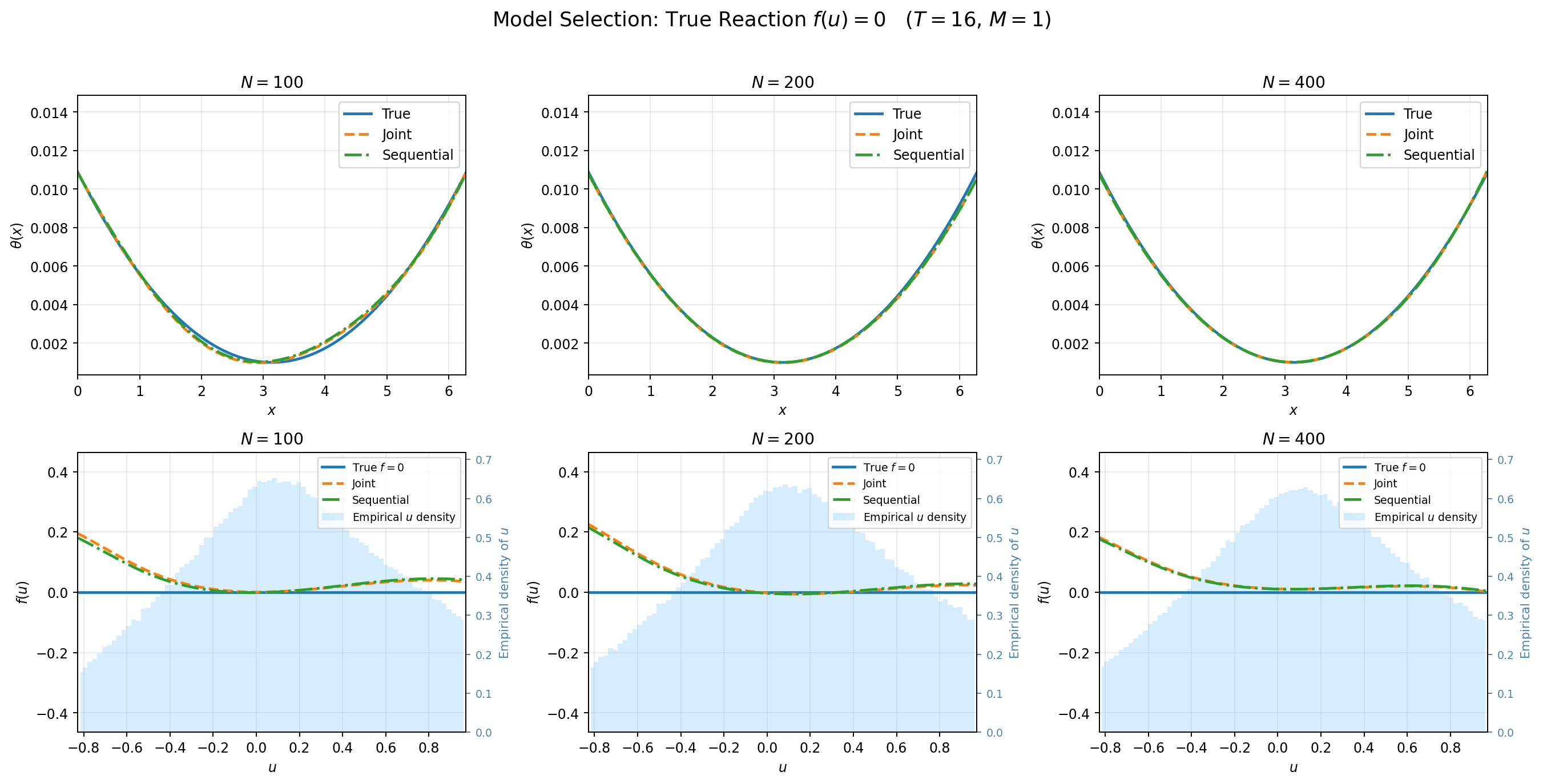}
    \caption{The same experiment with $T=16$ and $M=1$. The reaction hypothesis space and plotting ranges are fixed to those used for $T=1$ in Figure~\ref{fig:Model_selection_T1}.}
    \label{fig:Model_selection_T16}
\end{figure}
Figure~\ref{fig:Model_selection_T16} shows that extending the observation horizon substantially reduces the spurious reaction estimate, particularly near frequently observed state values. This is evidence of improved recovery of $f\equiv0$, rather than a formal model-selection consistency result.

\begin{table}[htbp]
    \centering
    \small
    \caption{Estimation errors for the purely diffusive model ($f\equiv0$), comparing $T=1$ and $T=16$ ($M=1$).}
    \label{tab:SPDE_errors_42}
    \begin{tabular}{cccrr}
        \hline
        $T$ & $N$ & Method & $E_{\theta}$ & $E_f$ \\
        \hline
        1 & 100 & Joint & $4.536\times 10^{-6}$ & $3.599\times 10^{-2}$ \\
        1 & 100 & Sequential & $4.702\times 10^{-6}$ & $3.339\times 10^{-2}$ \\
        1 & 200 & Joint & $1.263\times 10^{-6}$ & $3.898\times 10^{-2}$ \\
        1 & 200 & Sequential & $1.214\times 10^{-6}$ & $3.641\times 10^{-2}$ \\
        1 & 400 & Joint & $1.020\times 10^{-7}$ & $4.912\times 10^{-2}$ \\
        1 & 400 & Sequential & $9.419\times 10^{-8}$ & $4.780\times 10^{-2}$ \\
        \hline
        16 & 100 & Joint & $1.801\times 10^{-7}$ & $5.077\times 10^{-3}$ \\
        16 & 100 & Sequential & $2.017\times 10^{-7}$ & $4.339\times 10^{-3}$ \\
        16 & 200 & Joint & $7.636\times 10^{-8}$ & $6.964\times 10^{-3}$ \\
        16 & 200 & Sequential & $6.276\times 10^{-8}$ & $6.205\times 10^{-3}$ \\
        16 & 400 & Joint & $1.551\times 10^{-8}$ & $5.052\times 10^{-3}$ \\
        16 & 400 & Sequential & $1.347\times 10^{-8}$ & $4.708\times 10^{-3}$ \\
        \hline
    \end{tabular}
\end{table}

\subsection{Empirical Study of Convergence Rate}\label{sec:empirical_convergence}
First, we fix $T=1$ and $M=1$, vary $N$, and estimate standard deviations using $R=50$ independent repetitions.
\begin{figure}[htbp]
    \centering
    \includegraphics[width=0.9\linewidth]{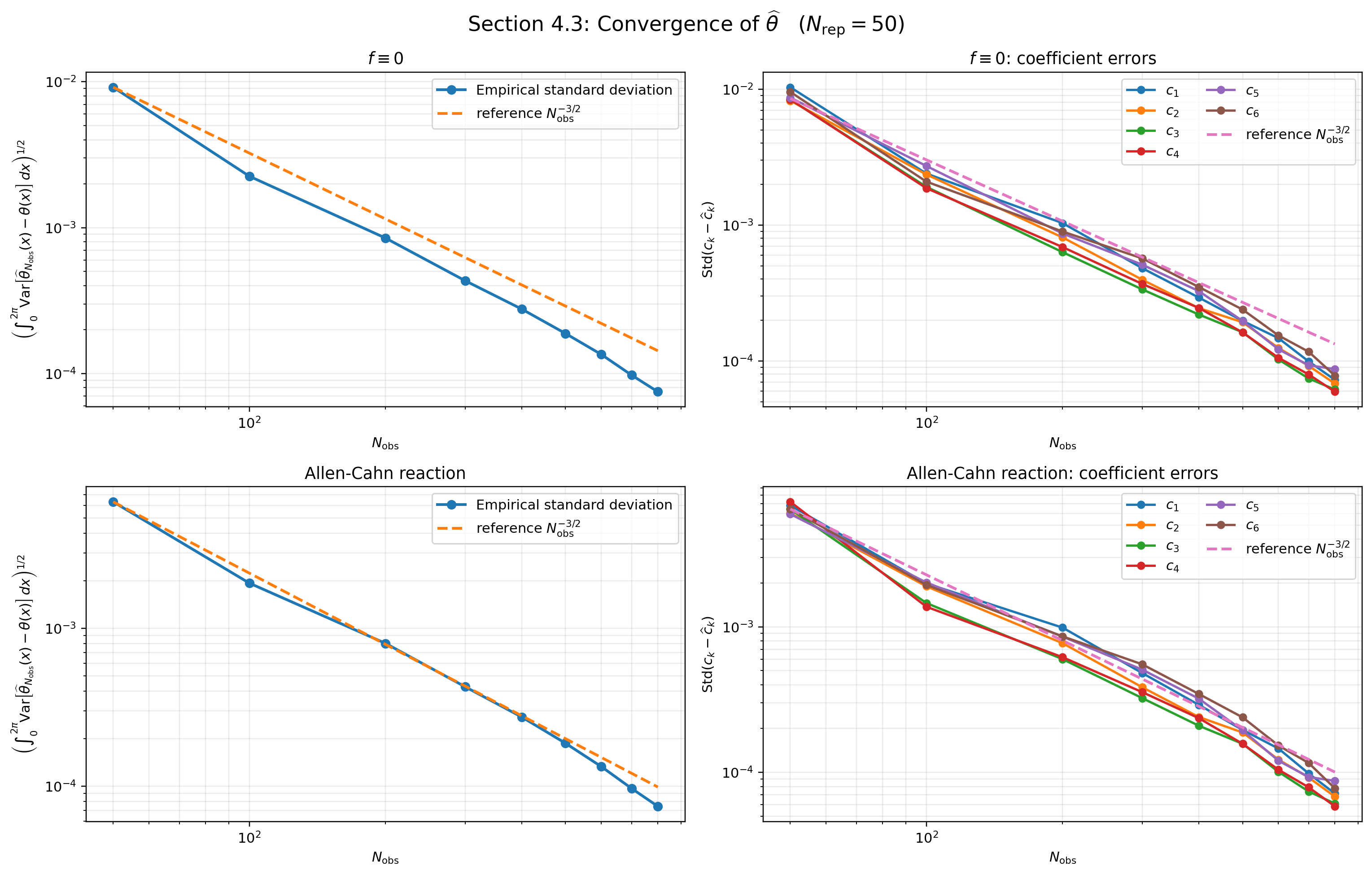}
    \caption{Convergence of $\hat\theta_N$ without a reaction (top row) and with the Allen--Cahn reaction (bottom row). Left: integrated pointwise standard deviation. Right: standard deviations of the diffusion coefficient estimates. Dashed lines indicate the reference rate $N^{-3/2}$.}
    \label{fig:Convergence_Theta}
\end{figure}
In Figure~\ref{fig:Convergence_Theta}, both function-level and coefficient-level standard deviations decrease at rates consistent with $N^{-3/2}$ over the tested range, with and without the reaction term.
Next, we fix $N=800$ and $M=1$, and increase $T$. Let $I_f$ be the fixed interval used to evaluate the estimated reaction.
\begin{figure}[htbp]
    \centering
    \includegraphics[width=0.7\linewidth]{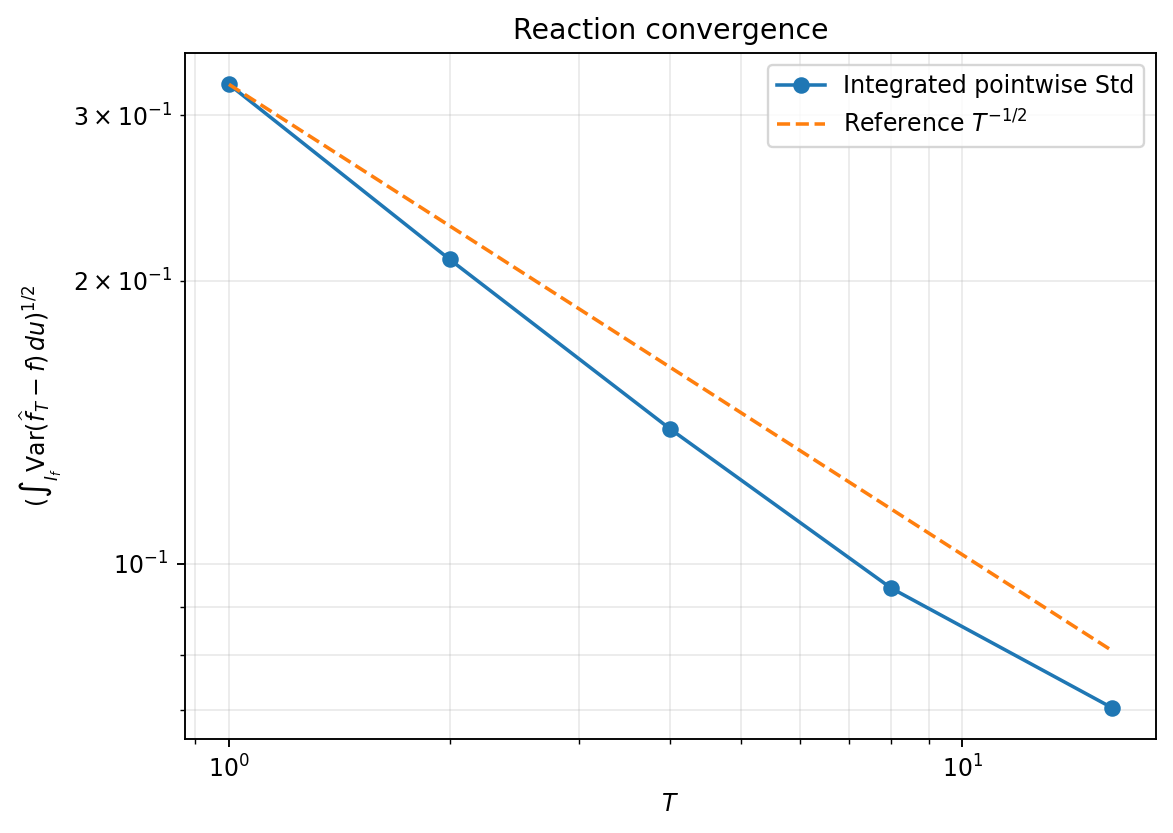}
    \caption{Convergence of the reaction estimator with increasing $T$ ($N=800$, $R=50$). The plotted statistic is $\bigl(\int_{I_f}\Var(\hat f_T(u)-f(u))\,du\bigr)^{1/2}$, compared with the reference rate $T^{-1/2}$.}
    \label{fig:Convergence_Reaction}
\end{figure}
Figure~\ref{fig:Convergence_Reaction} shows a decrease consistent with the $T^{-1/2}$ reference rate, indicating improved reaction estimation over longer observation horizons.
\subsection{Empirical Study of Asymptotic Variance}\label{sec:asymptotic_variance}
Suppose that the true diffusion function belongs to the hypothesis space $\gH_n^\theta$, with
\[
    \theta(x)=\sum_{i=1}^{n}a_i\psi_i(x),
    \qquad
    \va=(a_1,\ldots,a_n)^{\intercal}.
\]
For an estimator based on $N$ observed modes, write
\[
    \hat\theta_N(x)=\sum_{i=1}^{n}\hat a_{N,i}\psi_i(x),
    \qquad
    \hat\va_N=(\hat a_{N,1},\ldots,\hat a_{N,n})^{\intercal},
\]
and define $\boldsymbol{\psi}(x)=(\psi_1(x),\ldots,\psi_n(x))^{\intercal}$. Since $\va$ is deterministic,
\begin{align*}
    \Var\bigl(\theta(x)-\hat\theta_N(x)\bigr)
    &=\Var\bigl((\va-\hat\va_N)^{\intercal}\boldsymbol{\psi}(x)\bigr)\\
    &=\boldsymbol{\psi}(x)^{\intercal}
      \Cov(\hat\va_N)\boldsymbol{\psi}(x).
\end{align*}
Thus the coefficient covariance matrix is independent of $x$, but the pointwise variance generally depends on $x$ through the basis functions.
We compare the constant diffusion $\theta(x)=0.01$ and the spatially varying diffusion $\theta(x)=0.001(x^2+1)$, both with $f\equiv0$, using $R=500$ repetitions.
\begin{figure}[htbp]
    \centering
    \includegraphics[width=0.9\linewidth]{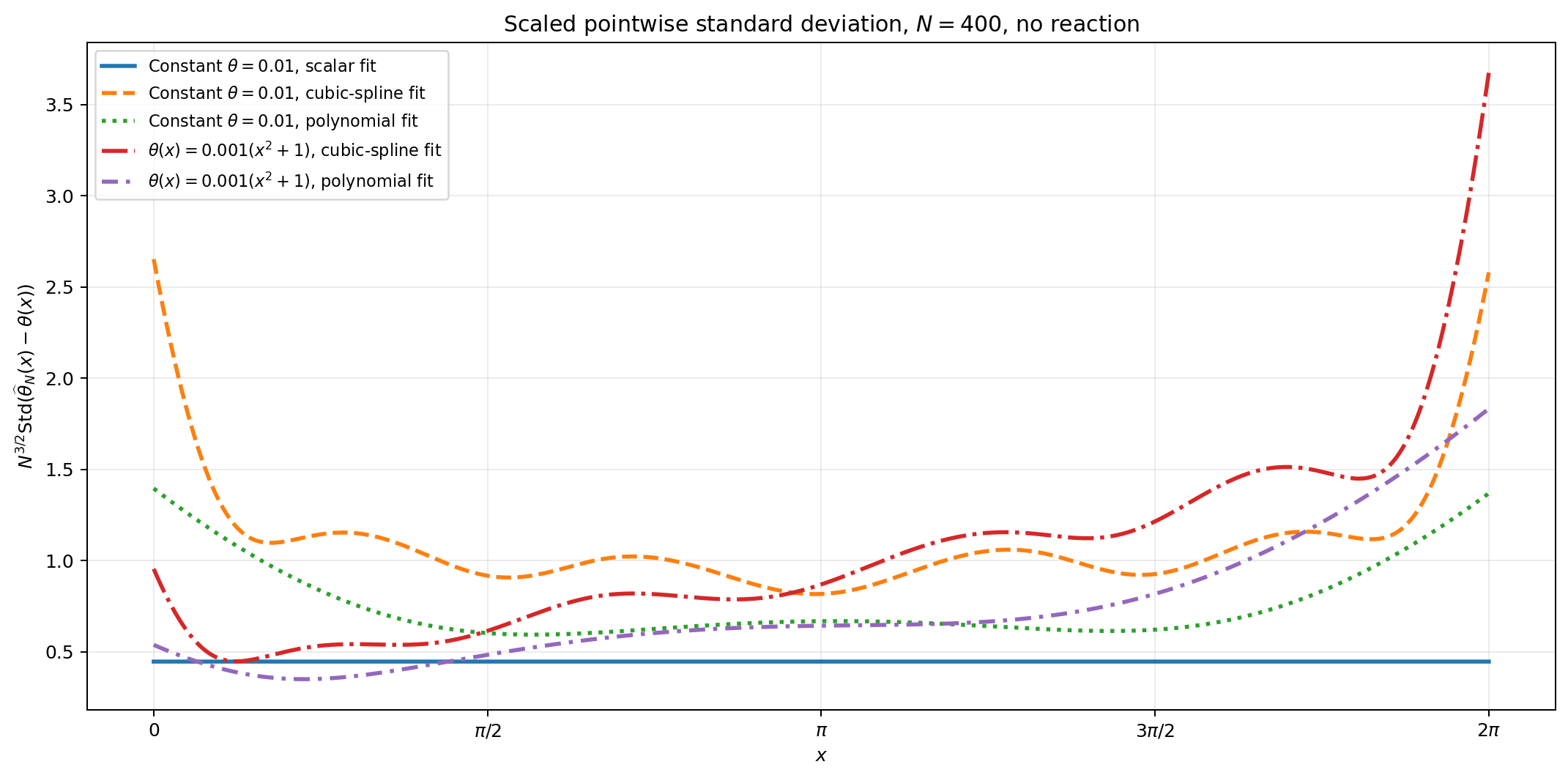}
    \caption{Scaled pointwise standard deviation $N^{3/2}\operatorname{Std}(\hat\theta_N(x)-\theta(x))$ at $N=400$, comparing scalar, polynomial, and cubic B-spline representations.}
    \label{fig:Pointwise_std}
\end{figure}
Figure~\ref{fig:Pointwise_std} shows constant pointwise variance for the scalar estimator and spatially varying variance for the function-valued estimators. The spline-based profiles exhibit more local variation than the polynomial-based profiles.
\begin{figure}[htbp]
    \centering
    \includegraphics[width=\linewidth]{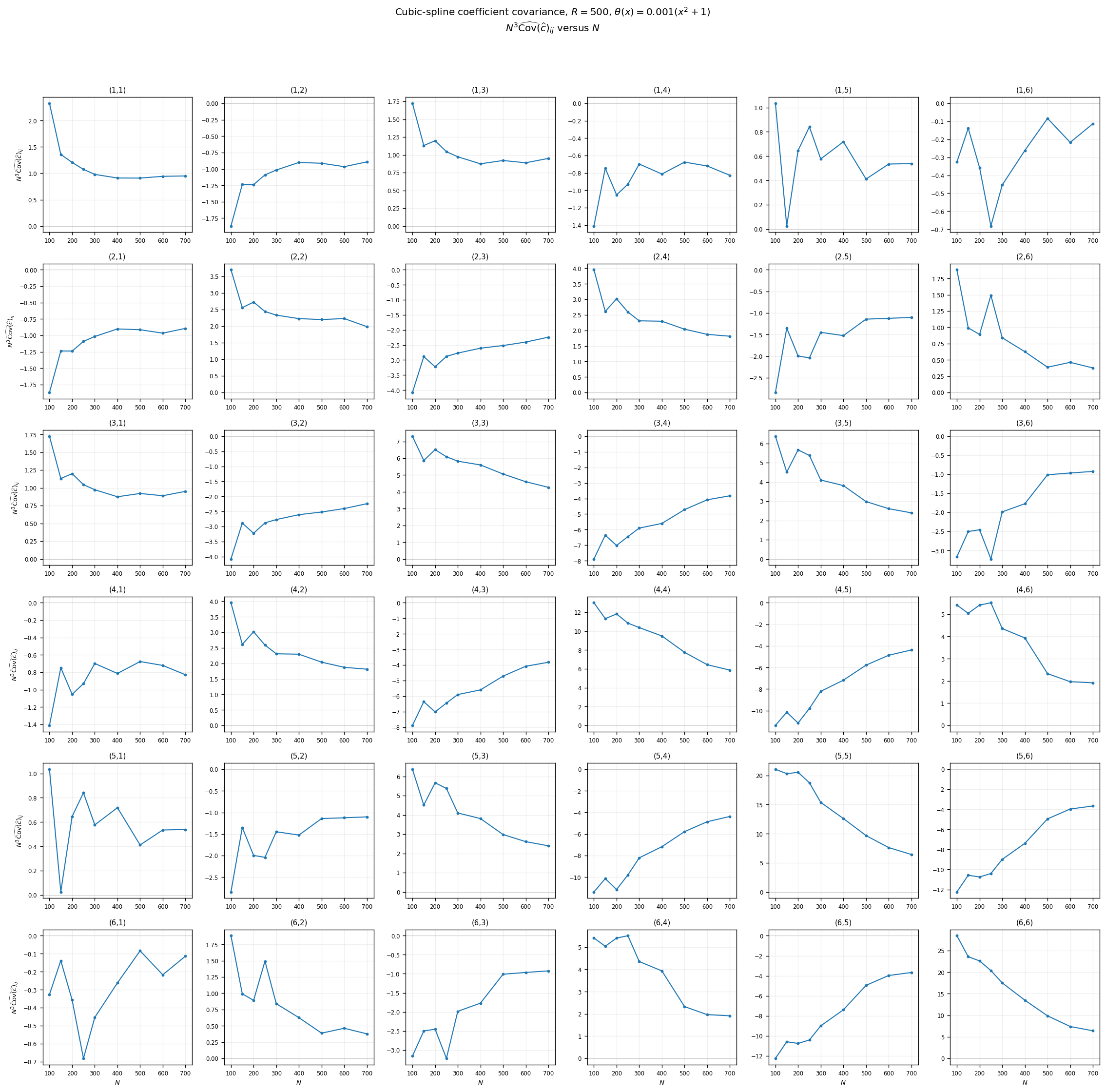}
    \caption{Entries of $N^3\widehat{\Cov}(\hat\va_N)$ versus $N$ for $\theta(x)=0.001(x^2+1)$, $f\equiv0$, and six cubic B-spline coefficients, estimated from $R=500$ repetitions.}
    \label{fig:Coefficient_Covariance_N}
\end{figure}
Figure~\ref{fig:Coefficient_Covariance_N} shows that several scaled covariance entries begin to stabilize as $N$ increases, whereas others continue to vary. The results are compatible with an $N^{-3}$ covariance scaling but do not establish convergence of every entry of the scaled covariance matrix.
\subsection{Effect of the Number of Trajectories}
We investigate the effect of the number of independent trajectories $M$ on estimation accuracy. We fix $N=400$ and $T=1$, and vary $M\in\{1,2,4,8,16\}$. For each $M$, we compute the functional errors defined in Section~3.4 over $R=100$ independent repetitions.
\begin{figure}[htbp]
    \centering
    \includegraphics[width=0.9\linewidth]{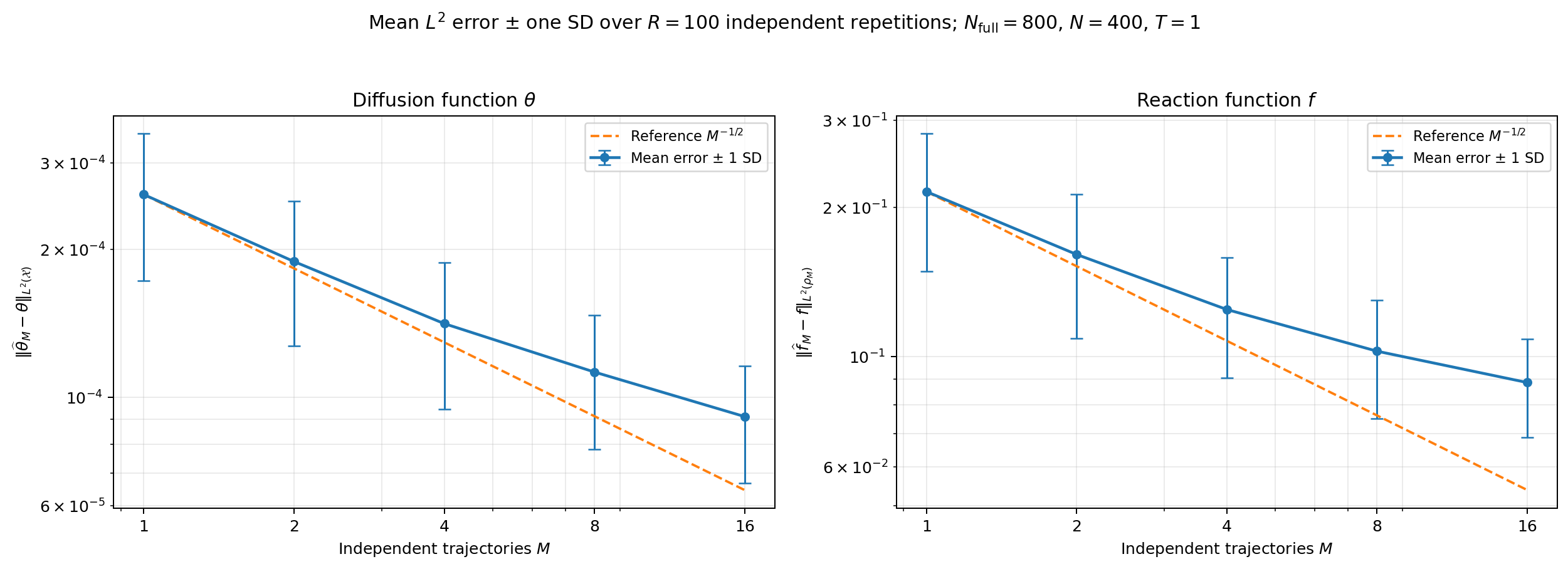}
    \caption{Mean $L^2$ estimation errors for $\theta$ (left) and
    $f$ (right) as $M$ increases. Error bars indicate one standard
    deviation across $R=100$ repetitions, and dashed lines show
    the reference rate $M^{-1/2}$.}
    \label{fig:Convergence_M}
\end{figure}
Figure~\ref{fig:Convergence_M} shows that the estimation errors
and their variability decrease as $M$ increases. Both errors
exhibit decreasing trends, although their decay becomes slower
than the reference rate $M^{-1/2}$ at larger $M$, particularly
for the reaction function.

\subsection{Sensitivity to the Learning Time Step}
The learning time step $\delta t$ is the spacing between observations
used in the estimating equations. We vary this spacing by subsampling
common reference trajectories while holding the simulation step
$\Delta t_{\mathrm{sim}}=0.001$ and $T=1$ fixed, with
$\delta t\in\{0.001,0.003,0.005,0.007,0.01\}$ and
$N\in\{200,400,800\}$. For each spacing, the time integrals in the
information matrix use left Riemann sums, and the score integrals use
left-endpoint features multiplied by the corresponding mode increments.
The functional errors are evaluated using the same norms across
spacings. The discretely sampled spectral estimators in
\cite{CDVK2020} provide a linear benchmark for this experiment.
\begin{figure}[htbp]
    \centering
    \includegraphics[width=\linewidth]{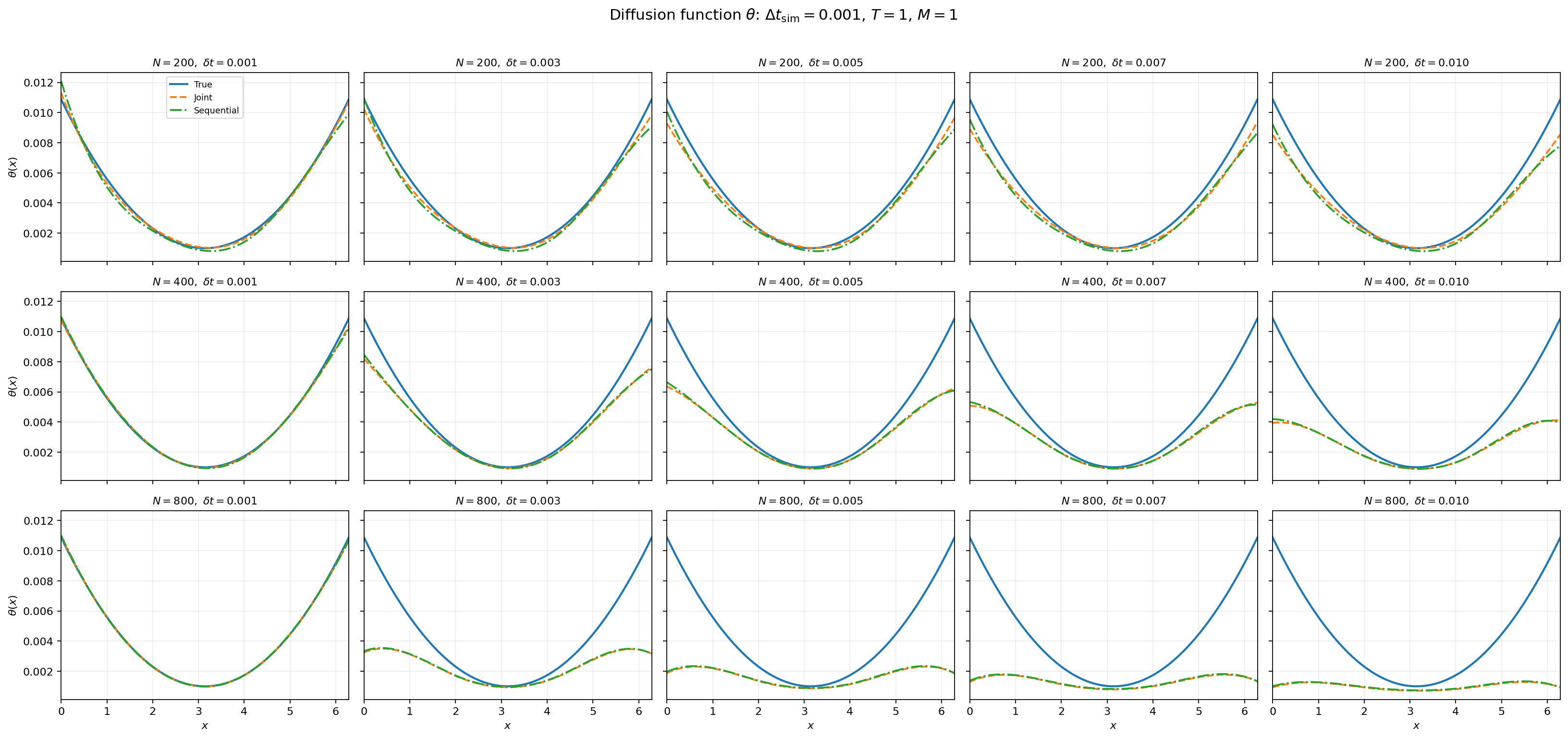}
    \caption{Diffusion function estimates for different numbers of
    observed modes $N$ (rows) and learning time steps $\delta t$
    (columns), comparing joint and sequential learning.}
    \label{fig:sensitivity_learning_timestep}
\end{figure}
Figure~\ref{fig:sensitivity_learning_timestep} shows that estimation
is accurate for small $\delta t$, while increasing the observation
spacing leads to larger errors, particularly when more modes are
observed. Interestingly, for a fixed $\delta t$, increasing
$N$ can even deteriorate the estimation accuracy.

This behavior can be explained by the different time scales of the
spectral modes. Since the Laplacian eigenvalues grow as
$\lambda_k=k^2/4$, higher-frequency modes evolve much faster than
lower-frequency modes and therefore require more frequent observations
to accurately capture their dynamics. When $\delta t$ is too large,
the observed increments of these rapidly evolving modes no longer
provide accurate approximations of their instantaneous drift.
Consequently, including additional high-frequency modes can introduce
misleading information into the estimating equations, effectively
acting as an additional source of estimation error rather than useful
information. This explains why increasing $N$ may worsen the learning
results under coarse temporal observations, despite providing more
spatial information.
\section{Conclusion}\label{sec:conclusion}
We studied the identification of a spatially varying diffusion coefficient and a nonlinear reaction function in a stochastic reaction-diffusion equation from continuous-time observations of finitely many Galerkin modes of a single trajectory. The negative log-likelihood of the closed Galerkin system is quadratic in the coefficients of the two basis expansions. Using this objective for the observed modes reduces joint estimation to solving a linear system. The block structure of this system makes explicit how the information about $\theta$ and $f$ is shared, and Lemma~\ref{lem:joint_identifiability_paper} reduces identifiability to the linear independence of the projected, trajectory-dependent diffusion and reaction features.

The numerical study reveals a clear division of labor between the two unknowns. The diffusion coefficient is identified through the high modes: the standard deviation of $\hat\theta$ decays at the rate $N^{-3/2}$, which agrees  with the rate of the classical spectral maximum likelihood estimator of a constant diffusivity in one space dimension \cite{HuebnerRozovskii1995}, and the coefficient covariance is compatible with an $N^{-3}$ scaling. This behavior is essentially unaffected by the nonlinear reaction, in agreement with the robustness of diffusivity estimation to lower-order terms \cite{PasemannStannat2020, ACP2023}, and it explains why the sequential estimator agrees with the joint estimator once enough modes are observed. However, when few modes are available, estimating both terms jointly is more accurate. The reaction function is a lower-order term whose information accumulates over time: its accuracy is governed mainly by the observation horizon and improves at a rate consistent with $T^{-1/2}$. Averaging over independent trajectories also reduces the errors. For larger $M$, however, the errors decrease more slowly than $M^{-1/2}$, which suggests that some errors do not average out. Possible sources include truncation to the observed modes and approximation in finite-dimensional hypothesis spaces. Finally, when the data are generated without a reaction, the fitted reaction is driven toward zero as $T$ increases, so the framework can also indicate whether a reaction term is present at all.

Several questions remain open. On the theoretical side, Section~\ref{sec:error_analysis} reduces consistency and asymptotic normality to bounds on the information matrix and on the projected closure residual; proving these bounds for the nonlinear equation with spatially varying $\theta$, in particular for the projected diffusion closure, is the main open step. A complete analysis must also account for the closure error incurred by truncating the diffusion coupling and the reaction to the observed modes, as well as for the numerical error of the Galerkin solver used to generate the data; the splitting techniques of \cite{CialencoGlattHoltz2011, PasemannStannat2020} provide a natural starting point. It also remains to determine how the dimensions of the hypothesis spaces should scale with $N$, $T$, and $M$ to balance approximation and estimation errors. On the modeling side, our framework assumes continuous-time observations, a known noise intensity and covariance, additive noise, and a one-dimensional domain. Natural extensions include data sampled discretely in time \cite{CDVK2020} or in physical space \cite{BibingerTrabs2020, HildebrandtTrabs2023}, joint estimation of the noise structure, multiplicative noise, higher-dimensional domains, coupled reaction-diffusion systems such as activator-inhibitor models \cite{PFABS2021}, and applications to experimental data.
\section*{Acknowledgment}
Cialenco acknowledges partial support from the National Science Foundation grant DMS-$2407549$.  Zhong acknowledges partial support from the National Science Foundation grant AoF-$2225507$.
\bibliography{SPDE_Esti}
\bibliographystyle{alpha}
\end{document}